\documentclass[final,12pt]{amsart}

\usepackage{amsmath,amssymb,esint,mathrsfs}
\usepackage{microtype}
\usepackage[final]{hyperref}

\usepackage{graphicx,tikz}
\usetikzlibrary{arrows.meta,decorations.pathreplacing,patterns.meta}

\newcommand{\BoundaryAnnuliDiagram}{%
  \resizebox{\linewidth}{!}{%
    \tikzset{
      rad/.style={font=\normalsize},
      region/.style={font=\large},
      contour/.style={line width=.87pt,line join=round},
      initial/.style={line width=.84pt,dash pattern=on 5pt off 2.5pt},
      vor/.style={line width=.85pt,dash pattern=on 4pt off 2.2pt
           on .44pt off 2.2pt,line cap=round},
      brace/.style={line width=.6pt,decorate,
           decoration={brace,amplitude=4.2pt}},
      tick/.style={line width=.54pt},
      measure/.style={line width=.53pt,
        >={Stealth[length=4.6pt,width=3.6pt]},<->},
      innerband/.style={
        pattern={Dots[distance=3.95pt,radius=.345pt]}},
      ray/.style={line width=.63pt},
      site/.style={draw=white,fill=black,line width=.7pt},
      key/.style={anchor=west,font=\small,inner sep=1pt}}%
    \begin{tikzpicture}[scale=1.22,every node/.style={inner sep=1.4pt}]
      \coordinate (p1) at (-5.16115,-0.82433);
      \coordinate (p2) at (-1.73164,-0.36736);
      \coordinate (p3) at (1.72754,-0.44225);
      \coordinate (p4) at (5.17095,-0.76513);
      \coordinate (yy) at (-1.2,3.92);
      \coordinate (zz) at (3.91203,4.33169);
      \begin{scope}
        \clip (-6.02,4.35495)
          arc (99.41538:78.35084:5.25)
          arc (116.82854:69.52001:5.25)
          arc (107.99958:65.41181:5.25)
          arc (103.87441:80.69302:5.25)
          -- (6.02,2.73331)
          arc (76.3584:113.35134:3.6)
          arc (55.93488:117.48134:3.6)
          arc (60.03825:126.30977:3.6)
          arc (68.86961:103.80214:3.6)
          -- cycle;
        \foreach \k in {-62,...,39}{
          \draw[line width=.17pt]
            ({.218*\k},2.2) -- ++(3.45,3.45);}
      \end{scope}
      \path[innerband] (-6.02,2.67172)
        arc (103.80214:68.86961:3.6)
        arc (126.30977:60.03825:3.6)
        arc (117.48134:55.93488:3.6)
        arc (113.35134:76.3584:3.6)
        -- (6.02,1.70819)
        arc (71.0535:126.041:2.615)
        arc (43.24522:130.17912:2.615)
        arc (47.34047:139.00665:2.615)
        arc (56.17272:109.17367:2.615)
        -- cycle;
      \draw[contour] (-6.02,1.64561)
        arc (109.17367:56.17272:2.615)
        arc (139.00665:47.34047:2.615)
        arc (130.17912:43.24522:2.615)
        arc (126.041:71.0535:2.615);
      \draw[contour] (-6.02,2.67172)
        arc (103.80214:68.86961:3.6)
        arc (126.30977:60.03825:3.6)
        arc (117.48134:55.93488:3.6)
        arc (113.35134:76.3584:3.6);
      \draw[contour] (-6.02,4.35495)
        arc (99.41538:78.35084:5.25)
        arc (116.82854:69.52001:5.25)
        arc (107.99958:65.41181:5.25)
        arc (103.87441:80.69302:5.25);
      \draw[line width=.64pt] (-6.02,4.67927) arc (99.3206:80.6794:37.17);
      \draw[initial] (-6.02,0.87333) arc (100.37743:79.62257:33.42);
      \draw[initial] (-6.02,2.90467) arc (99.78552:80.21448:35.42);
      \draw[initial] (-6.02,3.91902) arc (99.5143:80.4857:36.42);
      \draw[line width=.87pt] (-6.02,-0.57136) arc (100.84338:79.15662:32);
      \draw[vor] (-3.5002,-0.192) -- (-4.1832,4.93386);
      \draw[vor] (0.00671,0) -- (0.11864,5.16981);
      \draw[vor] (3.48797,-0.19066) -- (3.97069,4.95731);
      \draw[brace] (-4.1582,5.37)
        -- (0.09364,5.37)
        node[midway,above=6pt,region] {$\operatorname{Vor}(p_2)$};
      \draw[brace] (0.14364,5.37)
        -- (3.94569,5.37)
        node[midway,above=6pt,region] {$\operatorname{Vor}(p_3)$};
      \draw[tick] (-6.02,-0.57136) -- ++(-.46,0)
        node[left=2.2pt,rad] {$1-Kh$};
      \draw[tick] (-6.02,0.87333) -- ++(-.46,0)
        node[left=2.2pt,rad] {$1-4h$};
      \draw[tick] (-6.02,2.90467) -- ++(-.46,0)
        node[left=2.2pt,rad] {$1-2h$};
      \draw[tick] (-6.02,3.91902) -- ++(-.46,0)
        node[left=2.2pt,rad] {$1-h$};
      \draw[tick] (-6.02,4.67927) -- ++(-.46,0)
        node[left=2.2pt,rad] {$1-\tfrac{h}{2}$};
      \draw[measure] (-6.27,0.89333)
        -- (-6.27,2.88467)
        node[midway,left=5pt,region] {$A_{j-1}$};
      \draw[measure] (-6.27,2.92467)
        -- (-6.27,3.89902)
        node[midway,left=5pt,region] {$A_j$};
      \draw[tick] (6.02,1.70819) -- ++(.49,0);
      \draw[tick] (6.02,2.73331) -- ++(.49,0);
      \draw[tick] (6.02,4.41576) -- ++(.49,0);
      \draw[measure] (6.27,1.72819)
        -- (6.27,2.71331)
        node[midway,right=5pt,region] {$A_{j-1}^-$};
      \draw[measure] (6.27,2.75331)
        -- (6.27,4.39576)
        node[midway,right=5pt,region] {$A_j^+$};
      \draw[ray] (p2)--(yy);
      \draw[ray] (p3)--(zz)--(p4);
      \filldraw[site] (yy) circle (2.45pt)
        node[left=4pt,font=\large,fill=white,inner sep=1.65pt] {};
      \filldraw[site] (zz) circle (2.45pt)
        node[above right=3.9pt,font=\large] {};
      \foreach \k in {1,...,4}{
        \filldraw[site] (p\k) circle (2.9pt);
        \node[below=4pt,font=\large] at (p\k) {$p_{\k}$};}
      \fill (-3.7,-1.2) circle (1.85pt);
      \fill (-1.18,-1.43) circle (1.85pt);
      \fill (2.17,-1.25) circle (1.85pt);
      \fill (4.67,-1.72) circle (1.85pt);
      \node[font=\Large] at (0,-1.035) {$\bar B_j$};
      \begin{scope}[yshift=-2.33cm]
        \draw[initial] (-7.68,0)--(-6.96,0);
        \node[key] at (-6.85,0) {Initial annuli};
        \draw[contour] (-4.55,0)--(-3.83,0);
        \node[key] at (-3.72,0) {Level sets of $d_{g_i(t_i)}(\cdot,N_j)$};
        \draw[vor] (.10,0)--(.82,0);
        \node[key] at (.93,0) {Voronoi boundaries};
        \fill (4.26,0) circle (1.85pt);
        \node[key] at (4.42,0) {Net $N_j$};
        \node[font=\small] at (6.88,0) {$h=h_j$};
      \end{scope}
    \end{tikzpicture}%
  }%
}

\allowdisplaybreaks[4]
\theoremstyle{remark}
\numberwithin{equation}{section}
\newtheorem{theorem}{Theorem}[section]
\newtheorem{corollary}[theorem]{Corollary}
\newtheorem{lemma}[theorem]{Lemma}
\newtheorem*{remark*}{Remark}
\DeclareMathOperator{\Ric}{Ric}
\DeclareMathOperator{\Rm}{Rm}

\DeclareMathOperator{\inj}{inj}
\DeclareMathOperator{\Vol}{Vol}
\DeclareMathOperator{\VolB}{VolB}

\author[S. Huang]{Shaochuang Huang}
\address[Shaochuang Huang]{School of Science, Shenzhen Campus of Sun Yat-sen
        University, No. 66, Gongchang Road, Guangming District, Shenzhen,
        Guangdong 518107, P. R. China.}
\email{huangshch23@mail.sysu.edu.cn}
\thanks{S. Huang is partially supported by a regular fund from Shenzhen Science
        and Technology Program No. JCYJ20240813151005007 and a start-up
        fund from SYSU}

\author[Z. Peng]{Zhuo Peng}
\address[Zhuo Peng]{School of Science, Shenzhen Campus of Sun Yat-sen
        University, No. 66, Gongchang Road, Guangming District, Shenzhen,
        Guangdong 518107, P. R. China.}
\email{pengzh55@mail2.sysu.edu.cn}

\begin{document}

\title[Volume upper bounds from small curvature concentration]
        {Volume upper bounds under a Sobolev inequality and small
        curvature concentration}
\subjclass[2020]{Primary 53C21; Secondary 53E20}
\keywords{Volume comparison, Sobolev inequality, curvature
        concentration, Ricci flow}

\begin{abstract}
    In this work, we establish a local volume upper bound for Riemannian
            manifolds of dimension $n\ge3$ under a Sobolev inequality and small
            curvature concentration.
    The upper bound for the volume ratios holds up to the full radius of the
            given ball and can be taken arbitrarily close to the Euclidean
            value.
    As applications, we remove the volume upper bound assumption in the Ricci
            flow existence theorems of Lee and Lee and, in the case of small
            curvature concentration, in their Gromov--Hausdorff compactness
            theorem.
    In the complete noncompact case, we show that manifolds satisfying a
            homogeneous Sobolev inequality and having sufficiently small
            curvature concentration are diffeomorphic to $\mathbb R^n$.
    Moreover, for any fixed base point, the diffeomorphism can be chosen to
            satisfy scale-invariant bi-H\"older estimates on all balls centered
            at that point, with both exponents tending to one as the curvature
            concentration tends to zero.
\end{abstract} 

\maketitle

\section{Introduction}
\label{sec:introduction}

In this paper, we study the comparison geometry of manifolds with small
        curvature concentration.
Let $(M^n,g)$ be a smooth Riemannian manifold of dimension $n\ge3$ and
        $\Omega\subset M$ an open set.
By the curvature concentration on $\Omega$ we mean
\[
    \|\Rm\|_{L^{n/2}(\Omega,g)}
    =\left(\int_\Omega|\Rm|_g^{n/2}\,d\mu_g\right)^{2/n}.
\]
This quantity is scaling-invariant.
We say that $(\Omega,g)$ has \emph{bounded curvature concentration} if this
        quantity is finite.
This condition has been extensively studied in the literature, see for example
        \cite{Nakajima88JFSUT,BKN89Inv,Anderson89JAMS,Anderson90Inv,AC91GAFA}.
When this quantity is sufficiently small in terms of certain geometric or
        analytic quantities, we say that $(\Omega,g)$ has \emph{small curvature
        concentration}.
Yang \cite{Yang92AnnSci} introduced the local Ricci flow to study convergence
        of Riemannian manifolds under integral curvature bounds.
He established Gromov--Hausdorff precompactness for closed manifolds with
        uniformly bounded diameter, assuming uniform noncollapsing at a fixed
        scale $\rho$ and sufficiently small $\rho^{2-n/p}\|\Ric\|_{L^p(M,g)}$
        for some fixed $p>n/2$.
Under the additional assumption of uniformly bounded curvature concentration,
        he used the local Ricci flow to show that each limit is a $C^1$
        manifold with a continuous Riemannian metric away from finitely many
        points.
These singularities are excluded if the curvature concentration is sufficiently
        small on every ball of radius $\rho$
        \cite[Theorem~2.1 and Corollaries~2.6 and~7.7]{Yang92AnnSci}.
Cheeger \cite{Cheeger03GAFA} systematically studied the singularities of
        noncollapsed Gromov--Hausdorff limits of manifolds with a uniform lower
        Ricci bound and integral curvature bounds.
In the case of bounded curvature concentration, he showed that the singular set
        is finite and that each singular point has a unique tangent cone
        isometric to the cone over a spherical space form.
His $\varepsilon$-regularity theorem further implies that the singular set is
        empty if the curvature concentration is sufficiently small.
Cheeger's method is elliptic.

In light of Yang's work, it is natural to ask under what additional assumptions
        small curvature concentration ensures short-time existence of the Ricci
        flow with quantitative smoothing estimates.
For complete Ricci flows with bounded curvature, Chan, Chen and Lee
        \cite[Theorem~1.2]{CCL22JFA} obtained such estimates assuming small
        curvature concentration and lower bounds for the Ricci curvature and
        local entropy of the initial metric.
In dimension $n\ge4$, Chan, Lee and the first-named author
        \cite[Theorem~1.1]{CHL24AnnPDE} established short-time existence and
        smoothing estimates for complete noncompact manifolds with possibly
        unbounded curvature.
Their assumptions included small curvature concentration, a lower bound for the
        local $\overline\nu$-entropy, volume doubling and upper bounds for
        volume ratios up to a fixed scale, and lower bounds for the scalar and
        Ricci curvatures.
The existence time and smoothing estimates were independent of the Ricci lower
        bound.
Martens \cite[Theorem~1.1]{Martens25BLMS} subsequently removed the volume
        doubling and the scalar curvature lower bound assumptions.
More recently, by localizing the construction, Lee and Lee
        \cite[Theorems~1.1 and~3.5]{LL26ComposMath} removed the Ricci lower
        bound assumption and obtained both local and global solutions in all
        dimensions $n\ge3$.
In addition to a Sobolev inequality and small curvature concentration on unit
        balls, both of their existence theorems still require the volume upper
        bound
\[
    \VolB_g(x,r)\le v_0r^n\qquad\text{for all}\quad 0<r\le1
\]
at each center $x$ of these balls.

In this paper, we will remove this volume upper bound, which is partially
        motivated by the work of Chen, Wei and Ye on closed manifolds.
Using the Ricci flow, they showed that a closed manifold is diffeomorphic to an
        infranilmanifold if its curvature concentration is sufficiently small
        in terms of the dimension and the Sobolev constant
        \cite[Theorems~A and~B]{CWY2203}.
Their work led us to expect that, on complete noncompact manifolds, a Sobolev
        inequality and small curvature concentration would suffice for
        short-time existence of the Ricci flow with quantitative estimates and
        would also yield topological rigidity.
The question of whether the volume upper bound can be removed was also pointed
        out explicitly by Martens
        \cite[remarks following Theorem~1.1 and Question~1]{Martens25BLMS} and
        by Lee and Lee
        \cite[discussion following Theorem~1.4 and Remark~5.2]{LL26ComposMath}.

By adapting an argument of Ye \cite[Section~6]{Ye15CMS}, Martens
        \cite[Lemma~3.1]{Martens25CVPDE} showed that a Sobolev inequality on a
        geodesic ball yields a uniform lower bound for the volume ratios of
        concentric balls.
Obtaining a corresponding upper bound seems more subtle.
On complete Riemannian manifolds satisfying a Euclidean Sobolev inequality,
        Carron \cite[Theorem~1.4]{Carron19AIF} established Euclidean volume
        growth under a suitable spectral condition on the negative part of the
        Ricci curvature.
See also \cite[Corollary~2.6]{Carron20MJM} for a related result under integral
        bounds on the negative part of the Ricci curvature.
Carron \cite[Theorem~1.20]{Carron19AIF} also obtained a local volume upper
        bound, which depends on the volume ratio upper bound of a larger ball
        and an integral involving the Dirichlet Green function and the negative
        part of the Ricci curvature.

In the following, we show that under a Sobolev inequality and sufficiently
        small curvature concentration on a geodesic ball, the volume ratios of
        all concentric balls, up to and including the original ball, admit a
        uniform upper bound without any a priori volume upper bound.
Moreover, this upper bound can be taken arbitrarily close to the Euclidean
        value $\omega_n$.

\begin{theorem}[Volume upper bound]
    \label{thm:volume}
    Given $n\ge3$, $S>0$ and $v>\omega_n$, there exists a constant
            $\varepsilon_*(n,S,v)>0$ with the following property.
    Let $(M^n,g)$ be a smooth Riemannian manifold, not necessarily complete.
    Fix $x\in M$ and $R>0$ with $B_g(x,R)\subset\subset M$.
    Suppose that
    \[
        \left(\int_{B_g(x,R)}|u|^{\frac{2n}{n-2}}\,d\mu_g\right)
                ^{\frac{n-2}{n}}
        \le S\int_{B_g(x,R)}
                \left(|\nabla u|_g^2+R^{-2}u^2\right)\,d\mu_g
    \]
    for all $u\in W^{1,2}_0(B_g(x,R))$, and that
    \[
        \|\Rm\|_{L^\frac{n}{2}(B_g(x,R),g)}\le\varepsilon
                \quad\text{for some}\quad\varepsilon\in(0,\varepsilon_*].
    \]
    Then
    \[
        \VolB_g(x,r)\le vr^n
        \qquad\text{for all}\quad r\in(0,R].
    \]
\end{theorem}

By applying Theorem~\ref{thm:volume} on each unit ball, we obtain the volume
        upper bound required in \cite[Theorems~1.1 and~3.5]{LL26ComposMath}.
We thus have the following two corollaries on the existence of Ricci flow.
Here $\nu$ denotes
        the local entropy recalled in Section~\ref{sec:preliminaries}.

\begin{corollary}[Local Ricci flow]
    \label{thm:local-existence}
    Given $n\ge3$ and $S>0$, there exist $\varepsilon_*(n,S)>0$,
            $\Lambda_1(n,S)>0$, $L(n,S)>0$, $r_1(n,S)>0$ and $\hat T(n,S)>0$
            with the following property.
    Let $(M^n,g_0)$ be a Riemannian manifold, not necessarily complete.
    Fix $x_0\in M$ and $\bar r\ge0$ with $B_{g_0}(x_0,\bar r+3)
            \subset\subset M$.
    Suppose that for all $x\in B_{g_0}(x_0,\bar r+2)$,
    \[
        \left(\int_{B_{g_0}(x,1)}|u|^{\frac{2n}{n-2}}\,d\mu_{g_0}\right)
                ^{\frac{n-2}{n}}
        \le S\int_{B_{g_0}(x,1)}
                \left(|\nabla u|_{g_0}^2+u^2\right)\,d\mu_{g_0}
    \]
    for all $u\in W^{1,2}_0(B_{g_0}(x,1))$, and
    \[
        \|\Rm\|_{L^{n/2}(B_{g_0}(x,1),g_0)}\le\varepsilon
        \quad\text{for some}\quad\varepsilon\in(0,\varepsilon_*].
    \]
    Then there exists a smooth Ricci flow $g(t)$ on
            $B_{g_0}(x_0,\bar r+1)\times[0,\hat T]$ with $g(0)=g_0$ satisfying:
    \begin{enumerate}
        \item[\textup{(1)}]
            $|\Rm|_{g(t)}(x)\le\Lambda_1t^{-1}(\varepsilon+t^{2/n})
                    \le1/(4(n-1))t^{-1}$;
        \item[\textup{(2)}]
            $\inj_{g(t)}(x)\ge\sqrt{\Lambda_1^{-1}t}$;
        \item[\textup{(3)}]
            $\|\Rm\|_{L^{n/2}(B_{g(t)}(x,1/2),g(t))}
                    \le\Lambda_1(\varepsilon+t^{2/n})$;
        \item[\textup{(4)}]
            $\nu(B_{g(t)}(x,2L\sqrt{\hat T}),g(t),L^2\hat T)\ge-\Lambda_1$,
    \end{enumerate}
    for all $x\in B_{g_0}(x_0,\bar r+1)$ and $0<t\le\hat T$.
    Moreover, for all $x,y\in B_{g_0}(x_0,r_1)$ and $0\le t\le\hat T$,
    \[
        \Lambda_1^{-1}d_{g(t)}(x,y)^{\frac{1}{1-2(n-1)\Lambda_1\varepsilon}}
        \le d_{g_0}(x,y)
        \le\Lambda_1 d_{g(t)}(x,y)^{\frac{1}{1+2(n-1)\Lambda_1\varepsilon}}.
    \]
\end{corollary}

\begin{corollary}[Global Ricci flow]
    \label{cor:smoothing}
    Given $n\ge3$ and $S>0$, there exist $\varepsilon_*(n,S)>0$,
            $\Lambda_1(n,S)>0$, $L(n,S)>0$ and $\hat T(n,S)>0$
            with the following property.
    Let $(M^n,g_0)$ be a complete noncompact Riemannian manifold.
    Suppose that for all $x\in M$,
    \[
        \left(\int_{B_{g_0}(x,1)}|u|^{\frac{2n}{n-2}}\,d\mu_{g_0}\right)
                ^{\frac{n-2}{n}}
        \le S\int_{B_{g_0}(x,1)}
                \left(|\nabla u|_{g_0}^2+u^2\right)\,d\mu_{g_0}
    \]
    for all $u\in W^{1,2}_0(B_{g_0}(x,1))$, and
    \[
        \|\Rm\|_{L^{n/2}(B_{g_0}(x,1),g_0)}\le\varepsilon
        \quad\text{for some}\quad\varepsilon\in(0,\varepsilon_*].
    \]
    Then there exists a smooth complete Ricci flow $g(t)$ on
            $M\times[0,\hat T]$ with $g(0)=g_0$ satisfying
    \begin{enumerate}
        \item[\textup{(1)}]
            $|\Rm|_{g(t)}(x)\le\Lambda_1\varepsilon t^{-1}$,
        \item[\textup{(2)}]
            $\inj_{g(t)}(x)\ge\sqrt{t}$,
        \item[\textup{(3)}]
            $\|\Rm\|_{L^{n/2}(B_{g(t)}(x,1/2),g(t))} \le\Lambda_1\varepsilon$,
        \item[\textup{(4)}]
            $\nu(B_{g(t)}(x,2L\sqrt{\hat T}),g(t),L^2\hat T)\ge-\Lambda_1$,
    \end{enumerate}
    for all $x\in M$ and $0<t\le\hat T$.
\end{corollary}

We next consider closed $n$-manifolds with uniformly bounded diameter, Sobolev
        constant and curvature concentration.
Assuming in addition a uniform upper bound on volume ratios up to scale one,
        Lee and Lee \cite[Theorem~1.3]{LL26ComposMath} proved Gromov--Hausdorff
        precompactness and showed that each limit is a topological manifold
        away from finitely many points.
When the curvature concentration is sufficiently small, each limit admits a
        smooth structure \cite[Remark~4.4]{LL26ComposMath}.
In this case, Theorem~\ref{thm:volume} allows us to remove the volume
        assumption.

\begin{corollary}[Gromov--Hausdorff compactness]
    \label{cor:compactness}
    Given $n\ge3$ and $S>0$, there exist constants $\varepsilon_*(n,S)>0$
            and $\alpha(n,S)\in(0,1)$ with the following property.
    Let $D>0$ and let $(M_i^n,g_i)$ be a sequence of closed Riemannian
            manifolds.
    Suppose that
    \[
        \left(\int_{M_i}|u|^{\frac{2n}{n-2}}\,d\mu_{g_i}\right)
                ^{\frac{n-2}{n}}
        \le S\int_{M_i}\left(|\nabla u|_{g_i}^2+u^2\right)\,d\mu_{g_i}
    \]
    for all $u\in W^{1,2}(M_i)$, and that
    \[
        \|\Rm\|_{L^{n/2}(M_i,g_i)}\le\varepsilon_*,
        \qquad \operatorname{diam}_{g_i}(M_i)\le D.
    \]
    Then $(M_i,d_{g_i})$ converges, after passing to a subsequence, in
            the Gromov--Hausdorff sense to a compact metric space
            $(X,d_\infty)$.
    Moreover, $X$ admits the structure of a smooth closed $n$-manifold
            such that, for any smooth Riemannian metric $g$ on $X$,
            the identity map
    \[
        \operatorname{id}:(X,d_\infty)\to(X,d_g)
    \]
    is bi-H\"older with exponent $\alpha$.
\end{corollary}

\begin{remark*}
Using Cheeger's result for tangent cones \cite[Theorem~10.2]{Cheeger03GAFA},
        Jiang and Wei \cite[Theorem~1.1]{JW25MathZ} proved diffeomorphism
        finiteness for noncollapsed closed $n$-manifolds with a uniform lower
        Ricci bound and uniformly bounded diameter and curvature concentration.
Lee and Lee \cite[discussion following Theorem~1.3]{LL26ComposMath} asked
        whether such a finiteness result holds without a lower Ricci bound.
For fixed $n$, $S$ and $D$, there are only finitely many diffeomorphism types
        among the manifolds in Corollary~\ref{cor:compactness}.
In fact, it suffices to assume the Sobolev inequality and small curvature
        concentration on each unit ball as in
        Corollary~\ref{thm:local-existence}.
To see this, apply Corollary~\ref{thm:local-existence} with $\bar r>D$.
By uniqueness of Ricci flow on closed manifolds, the resulting Ricci flow is
        independent of the choice of the base point.
Hence, by subdividing minimizing geodesics with respect to the initial metric
        and applying the distance estimate to each segment, we obtain a uniform
        diameter bound along the flow.
In view of the curvature and injectivity radius estimates, the assertion
        follows from Hamilton's compactness theorem \cite{Hamilton95AJM}.
This argument does not settle the question of Lee and Lee when the curvature
        concentration is merely bounded.
\end{remark*}

We now consider the question of when a complete noncompact Riemannian manifold
        $M^n$ is diffeomorphic to $\mathbb R^n$.
For previous results in this direction, see for example
        \cite{Cheeger03GAFA,CCL22JFA,CHL24AnnPDE,Martens25BLMS,%
            CM26CAG,HP26BLMS}
        and the references therein.
In \cite[Theorem~1.4]{LL26ComposMath}, Lee and Lee proved that this is the case
        if $n\ge3$, $M$ satisfies a homogeneous Sobolev inequality, the volume
        ratios are uniformly bounded above and the curvature concentration is
        sufficiently small.
They asked if the volume upper bound can be removed both here and in their
        long-time existence theorem \cite[Theorem~5.1]{LL26ComposMath}.
By applying Theorem~\ref{thm:volume} to balls of arbitrary radii, we see that
        the answer is affirmative.

As Lee and Lee pointed out, their local smoothing theorem
        \cite[Theorem~1.1]{LL26ComposMath} implies the existence of local
        bi-H\"older coordinates.
Under the assumptions of the following corollary, one can obtain such
        coordinates at any scale by rescaling.
However, the coordinates so obtained may depend on the scale.
We shall prove that for each $p\in M$, the second method in our work
        \cite[Section~2]{HP26BLMS} yields a single diffeomorphism
        $\Psi:M\to\mathbb R^n$ satisfying scale-invariant bi-H\"older estimates
        on all balls centered at $p$.
Moreover, both exponents tend to one as the curvature concentration tends to
        zero.

\begin{corollary}[Diffeomorphism to $\mathbb R^n$]
    \label{cor:global}
    Given $n\ge3$ and $S>0$, there exist constants $\hat C(n,S)\ge1$ and
            $\varepsilon_*(n,S)\in(0,1/\hat C)$ with the following property.
    Let $(M^n,g_0)$ be a complete noncompact Riemannian manifold.
    Suppose that
    \[
        \left(\int_M|u|^{\frac{2n}{n-2}}\,d\mu_{g_0}\right)
                ^{\frac{n-2}{n}}
        \le S\int_M|\nabla u|_{g_0}^2\,d\mu_{g_0}
    \]
    for all $u\in W^{1,2}_0(M)$, and that
    \[
        \|\Rm\|_{L^{n/2}(M,g_0)}\le\varepsilon
                \quad\text{for some}\quad\varepsilon\in(0,\varepsilon_*].
    \]
    Then for each $p\in M$, there exists a diffeomorphism
            $\Psi:M\to\mathbb R^n$ with $\Psi(p)=0$ such that
    \begin{equation}
        \label{eq:bi-holder}
        \hat C^{-1}\left(\frac{d_{g_0}(x,y)}{2R}\right)^{1+\hat C\varepsilon}
        \le\frac{|\Psi(x)-\Psi(y)|}{2R}
        \le \hat C\left(\frac{d_{g_0}(x,y)}{2R}\right)^{1-\hat C\varepsilon}
    \end{equation}
    for all $R>0$ and $x,y\in B_{g_0}(p,R)$.
\end{corollary}

We should mention that if $n=3$, it follows from a result of Carron
        \cite[Theorem~A]{Carron2603} and H\"older's inequality that under the
        above Sobolev inequality, $M$ is diffeomorphic to $\mathbb R^3$
        provided $S\|\rho_-\|_{L^{3/2}(M,g_0)}<1/2$, where $\rho_-$ is the
        negative part of the least eigenvalue of $\Ric_{g_0}$.
For $n\ge3$, using the long-time existence theorem of Chau and Martens
        \cite[Theorem~1.2]{CM26CAG}, we proved in
        \cite[Corollary~1.3]{HP26BLMS} that if $g_0$ has bounded curvature, one
        may take $\varepsilon_*=\delta(n)/S$ for the diffeomorphism conclusion.
Here we do not assume that $g_0$ has bounded curvature, but the dependence of
        $\varepsilon_*$ on $S$ is implicit.

\begin{remark*}
We should mention that Lemma~\ref{lem:small-radius-volume} suffices for all
        four corollaries.
For Corollary~\ref{thm:local-existence}, after rescaling we apply
        \cite[Theorem~1.1]{LL26ComposMath} on a slightly larger domain.
By the shrinking balls lemma and Lemma~\ref{lem:distance-interior}, we can use
        the covering estimate \eqref{eq:homogeneous-cover} at time zero to
        cover each $B_{g(t)}(x,1/2)$ by a uniformly bounded number of smaller
        $g(t)$-balls on which the curvature concentration estimate holds.
For Corollaries~\ref{cor:smoothing} and~\ref{cor:compactness}, the upper and
        lower volume bounds at small radii hold at every point.
Hence by \eqref{eq:homogeneous-cover} the volume ratios are uniformly bounded
        above up to radius one.
For Corollary~\ref{cor:global}, one need only apply
        Lemma~\ref{lem:small-radius-volume} to arbitrarily large balls.
The point of Theorem~\ref{thm:volume} is that under the assumptions on
        $B_g(x,R)$ alone, one obtains an upper bound for the volume ratios of
        all concentric balls, including $B_g(x,R)$ itself.
Moreover, the upper bound can be made arbitrarily close to $\omega_n$ by taking
        the curvature concentration sufficiently small.
\end{remark*}

Throughout this paper, all manifolds are assumed to be smooth, connected and
        without boundary, and all metrics are assumed to be smooth.

We organize the paper as follows.
In Section~\ref{sec:preliminaries}, we recall some results on local entropy and
        Sobolev inequalities, as well as some volume and covering estimates.
In Section~\ref{sec:estimates}, we estimate distance expansion and obtain some
        local curvature estimates along the Ricci flow.
In Section~\ref{sec:volume}, we first prove Lemma~\ref{lem:small-radius-volume}
        and then use it to prove Theorem~\ref{thm:volume}.
We finally give the proofs of
        Corollaries~\ref{thm:local-existence}--\ref{cor:global}.
\medskip

{\bf Acknowledgments.}
The authors would like to thank Man-Chun Lee for his interest in and for his
        very useful suggestions on this work.
\medskip

{\bf AI disclosure statement.}
In mid-October 2026, ChatGPT proposed a proof that the volume upper bound
        assumption in the short-time existence theorem of Lee and Lee could be
        removed.
Subsequent discussions with the model led to the proof of the volume upper
        bound in Theorem~\ref{thm:volume} and to successive refinements of the
        distance and curvature estimates in Section~\ref{sec:estimates}.
The authors subsequently rewrote all the proofs in full detail and verified
        each step of the arguments.
At the final stage of preparing the manuscript, the authors also used ChatGPT
        to improve the exposition and to draw a figure in Section~\ref{sec:volume}.
The authors take full responsibility for the mathematical content and the final
        presentation of the paper.

\section{Preliminaries} \label{sec:preliminaries}

Throughout this section, let $(M^n,g)$, $n\ge3$, be a smooth Riemannian
        manifold, not necessarily complete.

\subsection{Entropy and Sobolev inequalities}

We recall Wang's localization of Perelman's entropy
        \cite[Section~2]{Wang18CambJ}, see also \cite{Perelman0211}.
Let $\Omega\subset M$ be a nonempty open set.
Define
\[
    \mathscr S(\Omega,g)
    :=\left\{\varphi\in W^{1,2}_0(\Omega)\ \middle|\
        \varphi\ge0,\ \int_\Omega\varphi^2\,d\mu_g=1\right\}.
\]
For $\varphi\in\mathscr S(\Omega,g)$ and $\tau>0$, define
\[
    \begin{aligned}
        \mathcal W(\Omega,g,\varphi,\tau)
        &:=\int_\Omega
            \left[\tau\left(\mathcal R_g\varphi^2
                    +4|\nabla\varphi|_g^2\right)
                    -\varphi^2\log\varphi^2\right]\,d\mu_g\\
        &\qquad-n-\frac n2\log(4\pi\tau),
    \end{aligned}
\]
and define
\[
    \begin{aligned}
        \mu(\Omega,g,\tau)
        &:=\inf\limits_{\varphi\in\mathscr S(\Omega,g)}
            \mathcal W(\Omega,g,\varphi,\tau),\\
        \nu(\Omega,g,\tau)
        &:=\inf\limits_{0<s\le\tau}\mu(\Omega,g,s).
    \end{aligned}
\]
The functionals $\overline{\mathcal W}$, $\overline\mu$, and
        $\overline\nu$ are defined by omitting the scalar curvature term.
If $\Omega\subset\subset M$, by the Sobolev embedding
        $W^{1,2}_0(\Omega)\hookrightarrow L^{2n/(n-2)}(\Omega,g)$,
        we know the integral of $\varphi^2\log\varphi^2$
        is continuous under strong $W^{1,2}$ convergence
        (see \cite[proof of Lemma~4.2]{HP2610b}).
Thus, we can restrict the infima defining $\mu$ and $\overline\mu$
        to smooth compactly supported functions.

We also write
\[
    \nu(M,g):=\inf\limits_{\tau>0}\mu(M,g,\tau),
    \qquad
    \overline\nu(M,g):=\inf\limits_{\tau>0}\overline\mu(M,g,\tau).
\]
For nonempty open sets $\Omega_1\subset\Omega_2\subset M$ and
        $0<\tau_1\le\tau_2$, we have
\[
    \begin{aligned}
        \nu(\Omega_1,g,\tau_1)
        &\ge\nu(\Omega_2,g,\tau_2),\\
        \overline\nu(\Omega_1,g,\tau_1)
        &\ge\overline\nu(\Omega_2,g,\tau_2).
    \end{aligned}
\]

We recall the relationship between the local entropy and the Sobolev
        inequality following \cite[Lemmas~3.2 and~3.3]{Martens25CVPDE}.
Assume that $\Omega\subset\subset M$ is connected.
For any $n\ge3$ and $A\ge0$, there exist constants $S(n,A)>0$ and
        $\delta(n,A)>0$ such that, for any $\tau>0$, if
\[
    \nu(\Omega,g,\tau)\ge-A,
    \qquad
    \|\Rm(g)\|_{L^{n/2}(\Omega,g)}\le\delta,
\]
then
\begin{equation}
    \label{eq:entropy-sobolev}
    \|u\|_{L^{\frac{2n}{n-2}}(\Omega,g)}^2
    \le S\int_\Omega
            \left(|\nabla u|_g^2+\tau^{-1}u^2\right)\,d\mu_g
\end{equation}
        for all $u\in W^{1,2}_0(\Omega)$.
The same conclusion holds if $\overline\nu(\Omega,g,\tau)\ge-A$,
        without a curvature assumption.
Conversely, if \eqref{eq:entropy-sobolev} holds with a constant $S>0$,
        then there exist constants $A(n,S)>0$ and $\delta(n,S)>0$ such that
\[
    \overline\nu(\Omega,g,\tau)\ge-A,
\]
and if in addition $\|\Rm\|_{L^\frac{n}{2}(\Omega,g)}\le\delta$, then
    $\nu(\Omega,g,\tau)\ge-A$.

\subsection{Volume and covering estimates}

Let $x\in M$ with $B_g(x,1)\subset\subset M$ and $S>0$.
Suppose that for all $u\in W^{1,2}_0(B_g(x,1))$,
\begin{equation}
    \label{eq:local-sob}
    \left(\int_{B_g(x,1)}|u|^{\frac{2n}{n-2}}\,d\mu_g\right)
            ^{\frac{n-2}{n}}
    \le S\int_{B_g(x,1)}
            \left(|\nabla u|_g^2+u^2\right)\,d\mu_g.
\end{equation}
By \cite[Lemma~3.1]{Martens25CVPDE}, there exists $\kappa(n,S)>0$ such that
\begin{equation}
    \label{eq:noncollapse}
    \VolB_g(x,r)\ge\kappa r^n
    \quad\text{for all}\quad0<r\le1.
\end{equation}
For any $\lambda\ge1$, let $\tilde g:=\lambda^2g$.
Since $B_{\tilde g}(x,1)\subset B_g(x,1)$, by \eqref{eq:local-sob}, we have
\begin{equation}
    \label{eq:local-sob-rescale}
    \begin{aligned}
        \|u\|_{L^{\frac{2n}{n-2}}
                (B_{\tilde g}(x,1),\tilde g)}^2
        &\le S\int_{B_{\tilde g}(x,1)}
                \left(|\nabla u|_{\tilde g}^2
                    +\lambda^{-2}u^2\right)\,d\mu_{\tilde g}\\
        &\le S\int_{B_{\tilde g}(x,1)}
                \left(|\nabla u|_{\tilde g}^2+u^2\right)
                \,d\mu_{\tilde g},
    \end{aligned}
\end{equation}
for all $u\in W^{1,2}_0(B_{\tilde g}(x,1))$.
Moreover, \eqref{eq:noncollapse} also holds for $\tilde g$
        with the same $\kappa$.

Let $x\in M$ and $R,\rho,\kappa,v>0$, and suppose
        $B_g(x,R+4\rho)\subset\subset M$.
Assume that, for every $z\in B_g(x,R)$,
\[
    \VolB_g(z,\frac{\rho}{2})\ge\kappa(\frac{\rho}{2})^n,
    \qquad
    \VolB_g(z,\frac{7\rho}{2})\le v(\frac{7\rho}{2})^n.
\]
Choose a maximal $\rho$-separated set $Z\subset B_g(x,R)$ containing $x$,
        see \cite[Exercise~1.6.4]{BBI01Book}.
Then
\begin{equation}
    \label{eq:homogeneous-cover}
    B_g(x,R)\subset\bigcup_{z\in Z}B_g(z,\rho),
    \qquad
    |Z|\le\left(\frac{7^nv}{\kappa}\right)^{\frac{R}{\rho}+1}.
\end{equation}
The covering estimate is standard, see \cite[\S2]{Kanai85JMSJ}
        and \cite[proof of Proposition~2.5]{HP2609} for example.

Let $D\subset\subset M$ be a fixed measurable set of positive volume
        and let $g(t)$ be a Ricci flow smooth near $\overline D$.
By H\"older's inequality, we have
\begin{equation}
    \label{eq:volume-variation}
    \begin{split}
        \left|\frac{d}{dt}\Vol_{g(t)}(D)^\frac{2}{n}\right|
                &\le\frac{2}{n}\Vol_{g(t)}(D)^\frac{2-n}{n}
                \int_D|\mathcal R|\,d\mu_{g(t)}\\
        &\le2(n-1)\|\Rm\|_{L^\frac{n}{2}(D,g(t))}.
    \end{split}
\end{equation}

\section{Local estimates along the Ricci flow} \label{sec:estimates}

We first estimate distance expansion under local $L^p$ curvature bounds,
        and then improve the local curvature estimates.

\subsection{Upper distance distortion}

We estimate distance expansion by averaging the lengths of curves near a
        minimizing geodesic, as in \cite[Section~3]{Streets16CPAM} for the $L^2$
        curvature flow.

\begin{lemma} \label{lem:distance-interior}
    Given $n\ge3$, $\alpha,i_0,\sigma>0$ and $p\in(\frac{n-1}{2},+\infty)$,
            there exist constants $C_1(n,p,\alpha,\sigma)>0$ and
            $\hat T_1(n,p,\alpha,i_0,\sigma)>0$ with the following property.
    Let $(M^n,g(t))$, $t\in[0,T]$, be a smooth Ricci flow, not necessarily
            complete.
    Suppose $q\in M$, $L\ge1$, $R\ge8\cdot2^{(n-1)\alpha}(L+1)$
            and $B_{g(t)}(q,R)\subset\subset M$ for all $t\in[0,T]$.
    Assume that, for all $0<t\le T$,
    \begin{align*}
        &|\Rm|_{g(t)}\le\frac{\alpha}{t}\quad\text{and}\quad
                \inj_{g(t)}\ge i_0\sqrt t\quad\text{on}\quad B_{g(t)}(q,R),\\
        &\sup_{z\in B_{g(t)}(q,R)}
                \|\Rm\|_{L^p(B_{g(t)}(z,\frac{1}{2}),g(t))}\le\sigma.
    \end{align*}
    Then, for all $x,y\in B_{g(0)}(q,L)$ and $0\le s\le t\le\min\{\hat T_1,T\}$,
            we have
    \begin{equation}
        \label{eq:distance-upper}
        d_{g(t)}(x,y)+1
        \le\exp(C_1t^\theta)\bigl(d_{g(s)}(x,y)+1\bigr),
    \end{equation}
    where $\theta:=(2p-n+1)/(2p+n-1)\in(0,1)$.
    In particular,
    \begin{equation}
        \label{eq:distance-upper-2}
        d_{g(t)}(x,y)\le d_{g(0)}(x,y)+C_1t^\theta\bigl(d_{g(0)}(x,y)+1\bigr).
    \end{equation}
\end{lemma}

\begin{proof}
    By restriction in time, we may assume that $T\le\hat T_1\le1$.
    Denote by $C$ various positive constants depending only on
            $n,p,\alpha,\sigma$.

    Fix $0<t_0<t_1\le\min\{2t_0,T\}$ and $x,y\in B_{g(t_0)}(q,2(L+1))$
            with $x\ne y$.
    We first prove
    \begin{equation}
        \label{eq:distance-dyadic-step}
        d_{g(t_1)}(x,y)+1
        \le(1+Ct_0^\theta)\bigl(d_{g(t_0)}(x,y)+1\bigr).
    \end{equation}

    Let $\ell:=d_{g(t_0)}(x,y)<4(L+1)$.
    Then $B_{g(t_0)}(x,\ell)\subset B_{g(t_0)}(q,6(L+1))\subset\subset M$.
    There exists a unit-speed minimizing geodesic $\gamma:[0,\ell]\to
            B_{g(t_0)}(q,6(L+1))$ from $x$ to $y$ with respect to $g(t_0)$.
    Denote by $P_a:T_xM\to T_{\gamma(a)}M$ the parallel
            transport along $\gamma$ with respect to $g(t_0)$.
    Let $K:=\alpha/t_0$ and choose $r>0$ such that
    \begin{equation}
        \label{eq:distance-tube-radius}
        r<i_0\sqrt{t_0},\qquad Kr^2\le\frac{1}{n},\qquad
        2^{(n-1)\alpha}r\le\frac{1}{8}.
    \end{equation}
    Since $r\le1/8$, we have $B_{g(t_0)}(\gamma(a),r)\subset
            B_{g(t_0)}(q,7(L+1))$ for all $a\in[0,\ell]$.
    Let $B_r:=\{v\in T_xM\mid|v|<r\}$.
    For $v\in B_r$, consider
    \[
        F(a,v):=\exp^{g(t_0)}_{\gamma(a)}(P_av),
        \qquad \gamma_v(a):=F(a,v),
        \qquad a\in[0,\ell].
    \]

    Since the local $L^p$ bound for curvature does not directly control
            the integral of $|\Rm|$ along $\gamma$, we consider the average
            over the family of curves $\gamma_v$.
    We first estimate the lengths of the curves $\gamma_v$ at time $t_0$.
    Denote by $L_{g(t)}$ the length with respect to $g(t)$.
    Let $J_a(\lambda):=\partial_a F(a,\lambda v)$ for $\lambda\in[0,1]$.
    Then $\gamma_v'(a)=J_a(1)$ and $J_a$ is a Jacobi field with
            $J_a(0)=\gamma'(a)$ and $J_a'(0)=0$.
    By the Jacobi equation and $|\Rm|_{g(t_0)}\le K$, we have
    \[
        |J_a''(\lambda)|\le K|v|^2|J_a(\lambda)|\le\frac{1}{n}|J_a(\lambda)|.
    \]
    It follows that $|J_a(\lambda)|\le2$ and hence
    \begin{equation}
        \label{eq:distance-tube-length}
        1-\frac{1}{n}\le|\gamma_v'(a)|\le 1+K|v|^2,
        \qquad
        L_{g(t_0)}(\gamma_v)\le(1+Kr^2)\ell.
    \end{equation}

    We next estimate the time derivative of the average length.
    For all $\tau\in[t_0,t_1]$, by the flow equation, we have
    \[
        B_{g(t_0)}(q,7(L+1))
        \subset B_{g(\tau)}\!\left(q,7(L+1)2^{(n-1)\alpha}\right)
        \subset B_{g(\tau)}(q,R),
    \]
    and hence
    \begin{equation}
        \label{eq:distance-tube-metric}
        2^{-2(n-1)\alpha}g(t_0)\le g(\tau)\le2^{2(n-1)\alpha}g(t_0)
                \quad\text{on }B_{g(t_0)}(q,7(L+1)).
    \end{equation}
    By \eqref{eq:distance-tube-length}, the above metric comparison and
            H\"older's inequality, we have
    \begin{align*}
        &\frac{d}{d\tau}\fint_{B_r}L_{g(\tau)}(\gamma_v)\,dv
                =-\fint_{B_r}\int_0^\ell
                \frac{\Ric_{g(\tau)}(\gamma_v',\gamma_v')}
                {|\gamma_v'|_{g(\tau)}}\,da\,dv\\
        &\qquad\le C\fint_{B_r}\int_0^\ell
                |\Rm|_{g(\tau)}(\gamma_v(a))\,da\,dv\\
        &\qquad\le C\ell^{1-\frac{1}{p}}\left(\fint_{B_r}\int_0^\ell
                |\Rm|_{g(\tau)}^p(\gamma_v(a))\,da\,dv\right)^\frac{1}{p}.
    \end{align*}

    Since $r<i_0\sqrt{t_0}\le\inj_{g(t_0)}(\gamma(a))$,
            $r\le1/\sqrt{nK}<\pi/\sqrt{K}$ and $|\Rm|_{g(t_0)}\le K$ on
            $B_{g(t_0)}(\gamma(a),r)$, by the pointwise volume density
            comparison in G\"unther's theorem
            \cite[proof of Theorem~11.14, (11.25)]{Lee18Book}, we have
    \begin{equation}
        \label{eq:distance-tube-jacobian}
        F(a,\cdot)^*d\mu_{g(t_0)}
                \ge\left(\frac{\sin(\sqrt K|v|)}{\sqrt K|v|}\right)^{n-1}dv
                \ge\frac12\,dv,
    \end{equation}
    where we used $\sin z/z\ge1-z^2/6$ for $0<z\le1$, $K|v|^2\le1/n$
            and Bernoulli's inequality in the last inequality.
    Let $\mathcal T:=\bigcup_{a\in[0,\ell]}B_{g(t_0)}(\gamma(a),r)$
            and $\chi_a$ be the characteristic function of
            $B_{g(t_0)}(\gamma(a),r)$.
    By Tonelli's theorem and \eqref{eq:distance-tube-jacobian}, we have
    \begin{equation}
        \label{eq:distance-tube-average}
        \begin{aligned}
            &\fint_{B_r}\int_0^\ell|\Rm|_{g(\tau)}^p(\gamma_v(a))\,da\,dv\\
            &\qquad\le\frac{2}{\omega_n r^n}\int_0^\ell\int_{B_r}
                    |\Rm|_{g(\tau)}^p(F(a,v))F(a,\cdot)^*\,d\mu_{g(t_0)}\,da\\
            &\qquad=\frac{2}{\omega_n r^n}\int_0^\ell\int_{\mathcal T}
                    |\Rm|_{g(\tau)}^p\chi_a\,d\mu_{g(t_0)}\,da\\
            &\qquad\le\frac{4}{\omega_nr^{n-1}}\int_{\mathcal T}
                    |\Rm|_{g(\tau)}^p\,d\mu_{g(t_0)}.
        \end{aligned}
    \end{equation}

    By \eqref{eq:distance-tube-radius} and \eqref{eq:distance-tube-metric},
            $\mathcal T$ can be covered by at most $2^{2+(n-1)\alpha}\ell+1$
            $g(\tau)$-balls of radius $1/2$.
    Consequently,
    \[
        \int_{\mathcal T}|\Rm|_{g(\tau)}^p\,d\mu_{g(t_0)}
        \le C\int_{\mathcal T}|\Rm|_{g(\tau)}^p\,d\mu_{g(\tau)}
        \le C(1+\ell)\sigma^p.
    \]
    Therefore, we obtain
    \[
        \frac{d}{d\tau}\fint_{B_r}L_{g(\tau)}(\gamma_v)\,dv
        \le C\sigma(1+\ell)r^{-\frac{n-1}{p}}.
    \]

    Finally, by \eqref{eq:distance-tube-metric}, we have
            $d_{g(t_1)}(x,y)\le L_{g(t_1)}(\gamma_v)+2^{1+(n-1)\alpha}r$
            for any $v\in B_r$.
    By averaging over $B_r$, we obtain
    \begin{align*}
        d_{g(t_1)}(x,y)&\le\fint_{B_r}L_{g(t_1)}(\gamma_v)\,dv
                +2^{1+(n-1)\alpha}r\\
        &\le\fint_{B_r}L_{g(t_0)}(\gamma_v)\,dv
                +C\sigma(1+\ell)t_0r^{-\frac{n-1}{p}}
                +2^{1+(n-1)\alpha}r\\
        &\le\ell+C(1+\ell)\left(\frac{r^2}{t_0}+t_0r^{-\frac{n-1}{p}}+r\right),
    \end{align*}
    where we used $t_1\le2t_0$, \eqref{eq:distance-tube-length} and
            $K=\alpha/t_0$.
    Take $r=t_0^{2p/(2p+n-1)}=t_0^{(1+\theta)/2}\le1$ which satisfies
            \eqref{eq:distance-tube-radius} by decreasing $\hat T_1$
            if necessary.
    Then we have
    \[
        d_{g(t_1)}(x,y)\le\ell+C(1+\ell)t_0^\theta,
    \]
    which proves \eqref{eq:distance-dyadic-step}.

    Suppose now that $0\le s<t\le T$ and $x,y\in\bigcap_{\tau\in[s,t)}
            B_{g(\tau)}(q,2(L+1))$ with $x\neq y$.
    We claim that
    \begin{equation}
        \label{eq:distance-interior-iteration}
        d_{g(t)}(x,y)+1\le\exp(Ct^\theta)\bigl(d_{g(s)}(x,y)+1\bigr).
    \end{equation}
    By translation in time, it suffices to prove the claim for $s=0$.
    As at time $t_0$, there exists a minimizing geodesic $\eta$ from $x$ to $y$
            with respect to $g(0)$ lying in $B_{g(0)}(q,6(L+1))$.
    For each $N\ge1$, by \eqref{eq:distance-dyadic-step}, we have
    \begin{align*}
        d_{g(t)}(x,y)+1&\le\prod_{j=1}^N\bigl(1+C(2^{-j}t)^\theta\bigr)
                \bigl(d_{g(2^{-N}t)}(x,y)+1\bigr)\\
        &\le\prod_{j=1}^N\exp\bigl(Ct^\theta\cdot2^{-j\theta}\bigr)
                \bigl(L_{g(2^{-N}t)}(\eta)+1\bigr)\\
        &\le\exp(Ct^\theta)\bigl(L_{g(2^{-N}t)}(\eta)+1\bigr).
    \end{align*}
    By letting $N\to\infty$, this proves \eqref{eq:distance-interior-iteration}.
    By decreasing $\hat T_1$ if necessary, we may assume
            $\exp(CT^\theta)\le2$.
    For any $z\in B_{g(0)}(q,L)$, we claim that $z\in\bigcap_{t\in[0,T)}
            B_{g(t)}(q,2(L+1))$.
    Otherwise, there is a time $t'\in(0,T)$ such that $z\in\bigcap_{t\in[0,t')}
            B_{g(t)}(q,2(L+1))$ but $d_{g(t')}(z,q)\ge2(L+1)$.
    By \eqref{eq:distance-interior-iteration} with $x=z$ and $y=q$ on $[0,t')$,
            we have $d_{g(t')}(z,q)<2(L+1)$, a contradiction.
    Therefore, the hypothesis of \eqref{eq:distance-interior-iteration} holds
            for all $x,y\in B_{g(0)}(q,L)$.
    Take $C_1:=2C$.
    Then $\exp(Ct^\theta)-1\le C_1t^\theta$ for all $t\in[0,T]$.
    This proves both \eqref{eq:distance-upper} and \eqref{eq:distance-upper-2}.
\end{proof}

For $p=n/2$, the distance estimates hold with $\theta=1/(2n-1)$ and
        the tube radius in the proof is $t_0^{n/(2n-1)}$.

\subsection{Local curvature estimates}

We adapt the local energy argument in the proof of
        \cite[Lemma~2.1]{LL26ComposMath} to estimate the curvature
        concentration on a smaller ball.
We use a high power of the cutoff function to obtain an error of
        arbitrarily high order in $t$,
        see \cite[Lemma~4.2 and Proposition~4.5]{CL2611}
        for a similar argument.
Under the following assumptions, we can improve the error $t^{2/n}$ in the
        curvature estimate of \cite[Proposition~2.6]{LL26ComposMath} to
        $t^{m+1}$ for any $m>0$ and the coefficient $C_2$ is independent of
        $\alpha$ in the assumption $|\Rm|_{g(t)}\le\alpha/t$.

\begin{lemma}
    \label{lem:higher-order-local-energy}
    Given $n\ge3$ and $m,\rho,\alpha,\sigma,A,\Lambda>0$,
            there exist constants $\varepsilon_*(n,A,\Lambda)>0$,
            $C_2(n,m,A)>0$ and $\hat T_2(n,\rho,\alpha,\sigma,A,\Lambda)>0$
            with the following property.
    Let $(M^n,g(t))$, $t\in[0,T]$, be a smooth Ricci flow,
            not necessarily complete.
    Fix $x\in M$ with $B_{g(t)}(x,4\rho)\subset\subset M$ for all $t\in[0,T]$.
    Suppose that for some $\varepsilon\in(0,\varepsilon_*]$,
    \[
        \|\Rm\|_{L^\frac{n}{2}(B_{g(0)}(x,4\rho),g(0))}\le\varepsilon,
    \]
    and that for all $t\in(0,T]$,
    \begin{align*}
        &|\Rm|_{g(t)}\le\frac{\alpha}{t}
                \quad\text{on}\quad B_{g(t)}(x,4\rho),\\
        &\nu(B_{g(t)}(x,4\rho),g(t),\sigma^2)\ge-A,\\
        &\|\Rm\|_{L^\frac{n}{2}(B_{g(t)}(x,4\rho),g(t))}
                \le\Lambda(\varepsilon+t^\frac{2}{n}).
    \end{align*}
    Then, for all $0<t\le\min\{\hat T_2,T\}$, we have
    \[
        |\Rm|_{g(t)}(x)
        \le C_2t^{-1}\left(\varepsilon+t^{m+1}\right).
    \]
\end{lemma}

\begin{proof}
    By restriction in time, we may assume that
            $T\le\hat T_2\le\min\{1,\sigma^2\}$.
    Let $\delta(n,A)>0$ be a sufficiently small constant to be determined
            later.
    Take $\varepsilon_*:=\delta/(2\Lambda)$ and choose $\hat T_2$ so that
            $\Lambda\hat T_2^{2/n}\le\delta/2$.
    Then for $0<t\le T$, we have
    \begin{equation}
        \label{eq:curvature-concentration}
        \|\Rm\|_{L^\frac{n}{2}(B_{g(t)}(x,4\rho),g(t))}\le\delta.
    \end{equation}
    By \eqref{eq:entropy-sobolev}, there exists a constant $S(n,A)>0$ such that
    \begin{equation}
        \label{eq:energy-fixed-local-sobolev}
        \|v\|_{L^\frac{2n}{n-2}(B_{g(t)}(x,4\rho),g(t))}^2
        \le S\int_{B_{g(t)}(x,4\rho)}
                (|\nabla v|^2+\sigma^{-2}v^2)\,d\mu_{g(t)},
    \end{equation}
    for all $v\in W^{1,2}_0(B_{g(t)}(x,4\rho))$.

    Let $\beta_n>0$ be the constant in the shrinking balls lemma
            \cite[Lemma~3.2]{ST22JDG} and decrease $\hat T_2$ if necessary
            so that $(1+\beta_n\sqrt\alpha)\sqrt{\hat T_2}\le\rho/4$.
    Choose a nonincreasing Lipschitz function $\eta$ equal to $1$ on
            $[0,3/2]$ and $0$ on $[2,\infty)$, with $|\eta'|\le2$.
    Consider
    \[
        \varphi(y,t):=\eta\left(\frac{d_{g(t)}(y,x)
                +\beta_n\sqrt{\alpha t}}{2\rho}\right).
    \]
    By the shrinking balls lemma \cite[Corollary~3.3]{ST22JDG},
            we know $\varphi$ is nonincreasing in time
            and supported in $\overline{B_{g(0)}(x,4\rho)}$.
    For $t>0$, its support lies in $B_{g(t)}(x,4\rho)$.
    Clearly, $\varphi$ is locally Lipschitz for $t>0$ with
            $|\nabla\varphi|\le1/\rho$ almost everywhere and
            $\varphi=1$ on $B_{g(t)}(x,2\rho)$.

    We first estimate the curvature concentration on $B_{g(t)}(x,2\rho)$
            using the weight $\varphi^{2k}$ for any $k>1$.
    Denote by $C_{n,k}$ various positive constants depending only
            on $n$ and $k$.
    For any $\zeta>0$, consider $u_\zeta:=(|\Rm|_{g(t)}^2+\zeta)^{1/2}$,
            $w:=\varphi^k u_\zeta^{n/4}$ and
            $E_\zeta(t):=\int_M w^2\,d\mu_{g(t)}$.
    Denote by $C_n$ various positive constants depending only on $n$.
    By the curvature evolution equation and Kato's inequality, we have
    \begin{align*}
        (\partial_t-\Delta_{g(t)})u_\zeta
                &=\frac{(\partial_t-\Delta)|\Rm|^2}{2u_\zeta}
                +\frac{|\nabla|\Rm|^2|^2}{4u_\zeta^3}\\
        &\le\frac{-2|\nabla\Rm|^2+C_n|\Rm|^3+2|\nabla|\Rm||^2}{2u_\zeta}\\
        &\le C_n|\Rm|^2.
    \end{align*}
    It follows that
    \begin{equation}
        \label{eq:u-zeta-power-evolution}
        \begin{aligned}
            (\partial_t-\Delta_{g(t)})u_\zeta^\frac{n}{2}&=\frac{n}{2}
                    u_\zeta^{\frac{n-2}{2}}(\partial_t-\Delta)u_\zeta
                    -\frac{n(n-2)}{4}u_\zeta^{\frac{n-4}{2}}
                    |\nabla u_\zeta|^2\\
            &\le C_n|\Rm|u_\zeta^\frac{n}{2}-|\nabla u_\zeta^\frac{n}{4}|^2.
        \end{aligned}
    \end{equation}
    Since $\varphi$ is nonincreasing in time, by H\"older's inequality,
            \eqref{eq:curvature-concentration},
            \eqref{eq:energy-fixed-local-sobolev} and decreasing $\delta$
            if necessary, we obtain, for almost every $0<t\le T$,
    \begin{align*}
        E_\zeta'(t)&=\frac{d}{dt}\int_M\varphi^{2k}u_\zeta^\frac{n}{2}\,d\mu\\
        &=2k\int_M\varphi^{2k-1}u_\zeta^\frac{n}{2}\partial_t\varphi\,d\mu
                +\int_M\varphi^{2k}\partial_t u_\zeta^\frac{n}{2}\,d\mu
                -\int_M\varphi^{2k}u_\zeta^\frac{n}{2}\mathcal R\,d\mu\\
        &\le\int_M\varphi^{2k}\Delta(u_\zeta^\frac{n}{2})\,d\mu
                +C_n\int_M|\Rm|w^2\,d\mu
                -\int_M\varphi^{2k}|\nabla u_\zeta^\frac{n}{4}|^2\,d\mu\\
        &\le\frac{1}{2}\int_M\varphi^{2k}|\nabla u_\zeta^\frac{n}{4}|^2\,d\mu
                +8\int_M u_\zeta^\frac{n}{2}|\nabla\varphi^k|^2\,d\mu\\
        &\qquad+C_n\delta S\int_M(|\nabla w|^2+\sigma^{-2}w^2)\,d\mu
                -\int_M\varphi^{2k}|\nabla u_\zeta^\frac{n}{4}|^2\,d\mu\\
        &\le8\int_M u_\zeta^\frac{n}{2}|\nabla\varphi^k|^2\,d\mu
                +\frac{1}{4}\int_M(|\nabla w|^2+\sigma^{-2}w^2)\,d\mu\\
        &\qquad+\frac{1}{2}\int_M\bigl(u_\zeta^\frac{n}{2}|\nabla\varphi^k|^2
                -\frac{1}{2}|\nabla w|^2\bigr)\,d\mu\\
        &=\int_M\left(\frac{17}{2}k^2|\nabla\varphi|^2
                +\frac{1}{4}\sigma^{-2}\varphi^2\right)
                \varphi^{2k-2}u_\zeta^\frac{n}{2}\,d\mu\\
        &\le C_{n,k}(\rho^{-2}+\sigma^{-2})E_\zeta(t)^{1-\frac{1}{k}}
                \left(\int_{\{\varphi>0\}}u_\zeta^\frac{n}{2}
                \,d\mu\right)^\frac{1}{k}.
    \end{align*}
    Therefore,
    \[
        E_\zeta(t)^\frac{1}{k}\le E_\zeta(0)^\frac{1}{k}
                +C_{n,k}(\rho^{-2}+\sigma^{-2})\int_0^t
                \left(\int_{\{\varphi>0\}}u_\zeta^\frac{n}{2}\,d\mu
                \right)^\frac{1}{k}\,ds.
    \]
    Since $\varphi=1$ on $B_{g(t)}(x,2\rho)$, by letting $\zeta\to0^+$, we have
    \[
        \left(\int_{B_{g(t)}(x,2\rho)}|\Rm|^\frac{n}{2}\,d\mu_{g(t)}
                \right)^\frac{1}{k}
                \le\varepsilon^\frac{n}{2k}+C_{n,k}(\rho^{-2}+\sigma^{-2})t.
    \]
    By decreasing $\hat T_2$ so that $(\rho^{-2}+\sigma^{-2})
            \sqrt{\hat T_2}\le1$, we obtain
    \begin{equation}
        \label{eq:energy-high-order-decay}
        \|\Rm\|_{L^\frac{n}{2}(B_{g(t)}(x,2\rho),g(t))}
                \le C_{n,k}\bigl(\varepsilon+t^\frac{k}{n}\bigr).
    \end{equation}

    We next use \cite[Theorem~3.1]{CCL22JFA} to estimate the
            pointwise curvature.
    By increasing $A$ if necessary, we may assume that $A\ge1000n$.
    Let $\hat T(n,A)>0$ be the constant in \cite[Theorem~3.1]{CCL22JFA}.
    By decreasing $\hat T_2$ if necessary, we may assume that
            $4A\sqrt{\hat T_2}\le2\rho$ and $\hat T_2\le4\rho^2\hat T$.
    Fix $t\in(0,T]$ and consider
    \[
        \tilde g(\tau):=(2\rho)^{-2}g(4\rho^2\tau),
        \qquad\tau\in\Bigl[0,\frac{t}{4\rho^2}\Bigr].
    \]
    Then we have
    \[
        B_{\tilde g(\tau)}(x,4A\sqrt\tau)
                \subset B_{\tilde g(\tau)}(x,1)
                =B_{g(4\rho^2\tau)}(x,2\rho)\subset\subset M,
    \]
    and
    \begin{align*}
        \nu(B_{\tilde g(\tau)}(x,4A\sqrt\tau),\tilde g(\tau),\tau)
        &=\nu(B_{g(4\rho^2\tau)}(x,4A\sqrt{4\rho^2\tau}),
                g(4\rho^2\tau),4\rho^2\tau)\\
        &\ge\nu(B_{g(4\rho^2\tau)}(x,4\rho),g(4\rho^2\tau),\sigma^2)\ge-A.
    \end{align*}
    Denote by $C_{n,A}$ various positive constants depending only
            on $n$ and $A$.
    By decreasing $\delta$ if necessary, we can apply
            \cite[Theorem~3.1]{CCL22JFA} to $\tilde g(\tau)$
            on $B_{\tilde g(\tau)}(x,1)$ and scale back to obtain
    \[
        t\,|\Rm|_{g(t)}(x)\le C_{n,A}\sup_{s\in(0,t]}
                \|\Rm\|_{L^\frac{n}{2}(B_{g(s)}(x,2\rho),g(s))}.
    \]
    Combining this with \eqref{eq:energy-high-order-decay} for $k=n(m+1)$,
            we obtain the desired curvature bound.
\end{proof}

\section{Proofs of the main results}
\label{sec:volume}

\subsection{A volume bound at small radii}

We will first show a volume upper bound at small radii, which is enough
        to derive the existence of Ricci flows, Gromov--Hausdorff precompactness and topological rigidity.

\begin{lemma}
    \label{lem:small-radius-volume}
    Given $n\ge3$ and $S>0$, there exists a constant $\varepsilon_0(n,S)>0$
            with the following property.
    Let $(M^n,g)$ be a smooth Riemannian manifold, not necessarily complete.
    Fix $x\in M$ and $R>0$ with $B_g(x,R)\subset\subset M$.
    Suppose that
    \[
        \left(\int_{B_g(x,R)}|u|^{\frac{2n}{n-2}}\,d\mu_g\right)
                ^{\frac{n-2}{n}}
        \le S\int_{B_g(x,R)}\left(|\nabla u|_g^2+R^{-2}u^2\right)\,d\mu_g
    \]
    for all $u\in W^{1,2}_0(B_g(x,R))$, and that
    \[
        \|\Rm\|_{L^{n/2}(B_g(x,R),g)}\le\varepsilon_0.
    \]
    Then
    \[
        \VolB_g(x,r)\le2\omega_n r^n\qquad\text{for all}\quad r\in(0,10^{-3}R].
    \]
\end{lemma}

\begin{proof}
    By scaling, we may assume $R=1$.
    Suppose the lemma fails.
    Then there exist $\varepsilon_i\to0^+$ and smooth Riemannian manifolds
            $(M_i^n,\tilde g_i)$ with balls
            $B_{\tilde g_i}(p_i,1)\subset\subset M_i$ satisfying the Sobolev
            inequality with the same constant $S$ and curvature concentrations
            at most $\varepsilon_i$, but
    \[
        \VolB_{\tilde g_i}(p_i,\tilde r_i)>2\omega_n \tilde r_i^n
        \quad\text{for some}\quad0<\tilde r_i\le10^{-3}.
    \]

    By the continuity of the volume ratio in the radius, we know that
            the set $\{(y,r)\in\overline{B_{\tilde g_i}(p_i,1/2)}
            \times(0,10^{-3}]\mid\VolB_{\tilde g_i}(y,r)=2\omega_n r^n\}$
            is nonempty.
    Choose $(x_i,r_i)$ in the set minimizing $d_{\tilde g_i}(y,p_i)+100r$.
    Then
    \begin{equation}
        \label{eq:bad-ball}
        \VolB_{\tilde g_i}(x_i,r_i)=2\omega_n r_i^n,
        \qquad d_{\tilde g_i}(x_i,p_i)+100r_i\le10^{-1}.
    \end{equation}
    We claim that for all $y\in B_{\tilde g_i}(x_i,50r_i)$ and $r\in(0,r_i/2]$,
    \begin{equation}
        \label{eq:selection}
        \VolB_{\tilde g_i}(y,r)\le2\omega_n r^n.
    \end{equation}
    Otherwise, there exist $y_1\in B_{\tilde g_i}(x_i,50r_i)$ and
            $s\in(0,r_i/2)$ such that
            $\VolB_{\tilde g_i}(y_1,s)=2\omega_n s^n$.
    Since $d_{\tilde g_i}(y_1,p_i)+100s<d_{\tilde g_i}(x_i,p_i)
            +100r_i\le10^{-1}$, we have $y_1\in B_{\tilde g_i}(p_i,1/2)$
            and hence the existence of $(y_1,s)$ contradicts the minimality
            of $(x_i,r_i)$.

    Consider $g_{i,0}:=4r_i^{-2}\tilde g_i$.
    By \eqref{eq:bad-ball} and \eqref{eq:selection}, we have
    \begin{equation}
        \label{eq:volume-value}
        \VolB_{g_{i,0}}(x_i,2)=2^{n+1}\omega_n,
    \end{equation}
    and for all $y\in B_{g_{i,0}}(x_i,100)$ and $r\in(0,1]$,
    \begin{equation}
        \label{eq:volume-upper-bound}
        \VolB_{g_{i,0}}(y,r)\le2\omega_n r^n.
    \end{equation}
    Since $B_{g_{i,0}}(y,1)=B_{\tilde g_i}(y,r_i/2)\subset
            B_{\tilde g_i}(p_i,1)$,
            by rescaling as in \eqref{eq:local-sob-rescale}
            and the small curvature assumption, we have
    \begin{equation}
        \label{eq:local-sob-rescale-2}
        \|u\|_{L^\frac{2n}{n-2}(B_{g_{i,0}}(y,1),g_{i,0})}^2
        \le S\int_{B_{g_{i,0}}(y,1)}
                \bigl(|\nabla u|_{g_{i,0}}^2+u^2\bigr)\,d\mu_{g_{i,0}}
    \end{equation}
    for all $u\in W^{1,2}_0(B_{g_{i,0}}(y,1))$, and
    \begin{equation}
        \label{eq:curvature-concentration-2}
        \|\Rm\|_{L^\frac{n}{2}(B_{g_{i,0}}(y,1),g_{i,0})}
                \le \|\Rm\|_{L^\frac{n}{2}(B_{\tilde g_i}(p_i,1),\tilde g_i)}
                \le\varepsilon_i.
    \end{equation}

    Let $\delta_1,\Lambda_1,L,\hat T>0$ be the constants in
            \cite[Theorem~1.1]{LL26ComposMath} with $v_0=2\omega_n$ and
            $C_s=S$.
    Since $B_{g_{i,0}}(x_i,52)\subset\subset B_{g_{i,0}}(x_i,100)$, we can
            apply \cite[Theorem~1.1]{LL26ComposMath} with $\bar r=49$ and
            $v_0=2\omega_n$ for all sufficiently large $i$ so that
            $\varepsilon_i\le\delta_1$ to obtain a Ricci flow $g_i(t)$
            on $B_{g_{i,0}}(x_i,50)\times[0,\hat T]$ with $g_i(0)=g_{i,0}$.
    For all $y\in B_{g_{i,0}}(x_i,50)$ and $0<t\le\hat T$, it satisfies
    \begin{align}
        &|\Rm|_{g_i(t)}(y)\le\frac{1}{4(n-1)t}, \label{eq:ll-curv}\\
        &\inj_{g_i(t)}(y)\ge\sqrt{\Lambda_1^{-1}t},\\
        &\|\Rm\|_{L^\frac{n}{2}(B_{g_i(t)}(y,\frac{1}{2}),g_i(t))}
                \le\Lambda_1\bigl(\varepsilon_i+t^\frac2n\bigr),
                \label{eq:ll-energy}\\
        &\nu(B_{g_i(t)}(y,2L\sqrt{\hat T}),g_i(t),L^2\hat T)
                \ge-\Lambda_1. \label{eq:ll-entropy}
    \end{align}

    Let $t_i:=\sqrt{\varepsilon_i}\to0^+$.
    We first use \eqref{eq:volume-variation} to compare the volume of
            the fixed ball $B_{g_{i,0}}(x_i,2)$ with respect to
            $g_{i,0}$ and $g_i(t_i)$.
    Denote by $C$ various positive constants depending only on $n$ and $S$.
    By \eqref{eq:ll-curv} and the shrinking balls lemma
            \cite[Corollary~3.3]{ST22JDG}, for sufficiently large $i$, we have
    \[
        B_{g_i(t)}(x_i,48)\subset\subset B_{g_{i,0}}(x_i,49)
        \quad\text{for all}\quad t\in[0,t_i].
    \]
    Then we can apply Lemma~\ref{lem:distance-interior} to $g_i(t)$ on
            $B_{g_{i,0}}(x_i,50)\times[0,t_i]$ with $p=n/2$,
            $\alpha=1/(4(n-1))$, $\sigma=1$, $i_0=\Lambda_1^{-1/2}$, $q=x_i$,
            $L=2$ and $R=48$ for sufficiently large $i$ to obtain
    \begin{equation}
        \label{eq:upper-distance-core}
        d_{g_i(t)}(y,z)\le d_{g_{i,0}}(y,z)+Ct^\frac{1}{2n-1},
    \end{equation}
    for all $y,z\in B_{g_{i,0}}(x_i,2)$ and $t\in[0,t_i]$.

    By \eqref{eq:local-sob-rescale-2}, \eqref{eq:noncollapse}
            and \eqref{eq:volume-upper-bound}, we can apply
            \eqref{eq:homogeneous-cover} with $x=x_i$, $R=2$ and $\rho=1/4$
            to obtain a covering of $B_{g_{i,0}}(x_i,2)$ by at most $N$
            $g_{i,0}$-balls of radius $1/4$ with centers in this ball,
            where $N>0$ depends only on $n$ and $S$.
    By \eqref{eq:upper-distance-core}, for sufficiently large $i$,
            the $g_i(t)$-balls of radius $1/2$ about the same centers
            cover $B_{g_{i,0}}(x_i,2)$ for all $t\in[0,t_i]$.
    By summing the integrals of $|\Rm|^{n/2}$ over these balls and using
            \eqref{eq:ll-energy}, we obtain
    \[
        \|\Rm\|_{L^\frac{n}{2}(B_{g_{i,0}}(x_i,2),g_i(t))}
                \le\Lambda_1 N^\frac2n\bigl(\varepsilon_i+t^\frac2n\bigr).
    \]
    By \eqref{eq:volume-value} and \eqref{eq:volume-variation}, we have
    \begin{equation}
        \label{eq:volume-error}
        \left|\Vol_{g_i(t_i)}(B_{g_{i,0}}(x_i,2))^\frac{2}{n}
            -(2^{n+1}\omega_n)^\frac{2}{n}\right|
            \le C\Bigl(\varepsilon_i t_i+t_i^{1+\frac{2}{n}}\Bigr)\to0.
    \end{equation}

    We next use Lemma~\ref{lem:higher-order-local-energy} to estimate
            the curvature on $B_{g_i(t_i)}(x_i,4)$.
    By the shrinking balls lemma \cite[Corollary~3.3]{ST22JDG},
            for sufficiently large $i$, we have
    \[
        B_{g_i(t)}(x_i,4)\subset\subset B_{g_{i,0}}(x_i,5)
        \quad\text{for all}\quad t\in[0,t_i].
    \]
    Take $\rho:=\min\{1/8,L\sqrt{\hat T}/2\}$.
    Fix $y\in B_{g_i(t_i)}(x_i,4)$.
    For sufficiently large $i$, we also have
    \[
        B_{g_i(t)}(y,4\rho)\subset\subset B_{g_{i,0}}(y,1)
        \quad\text{for all}\quad t\in[0,t_i].
    \]
    Recalling \eqref{eq:curvature-concentration-2}, we can apply
            Lemma~\ref{lem:higher-order-local-energy} to $g_i(t)$
            with $x=y$, $m=1$, $\alpha=1/(4(n-1))$, $\sigma=L\sqrt{\hat T}$
            and $A=\Lambda=\Lambda_1$ to obtain
    \begin{equation}
        \label{eq:curvature-estimate-core}
        |\Rm|_{g_i(t_i)}(y)\le Ct_i^{-1}\left(\varepsilon_i+t_i^2\right)
                =2C\sqrt{\varepsilon_i}\to0.
    \end{equation}

    Let $R_i:=2+Ct_i^{1/(2n-1)}\to2$.
    By \eqref{eq:upper-distance-core} with $z=x_i$, for sufficiently large $i$,
            we have
    \[
        B_{g_{i,0}}(x_i,2)\subset B_{g_i(t_i)}(x_i,R_i)
                \subset B_{g_i(t_i)}(x_i,4).
    \]
    By \eqref{eq:curvature-estimate-core} and volume comparison, we have
    \[
        \limsup_{i\to\infty}\Vol_{g_i(t_i)}(B_{g_{i,0}}(x_i,2))
                \le\limsup_{i\to\infty}\VolB_{g_i(t_i)}(x_i,R_i)
                \le 2^n\omega_n,
    \]
    which contradicts \eqref{eq:volume-error}.
    This completes the proof.
\end{proof}

\subsection{Proof of Theorem~\ref{thm:volume}}
\label{subsec:interior-volume}

We first estimate the volume of each concentric ball of radius $r<R$.
To obtain the estimate at $r=R$, we compare the volumes of successive
        annuli near the boundary.

\begin{proof}
    By scaling, we may assume that $R=1$.
    For any $r\in(0,1]$, consider $\tilde g:=r^{-2}g$.
    By \eqref{eq:local-sob-rescale}, the Sobolev inequality holds on
            $B_{\tilde g}(x,1)$ with the same constant $S$.
    So we only need to prove the case $r=1$.
    It suffices to show that for any $\varepsilon_i\to0^+$ and smooth
            Riemannian manifolds $(M_i^n,g_{i,0})$ with balls
            $B_{g_{i,0}}(x_i,1)\subset\subset M_i$ satisfying the Sobolev
            inequality with the same constant $S$ and curvature concentration
            at most $\varepsilon_i$, we have
    \begin{equation}
        \label{eq:volume-limsup}
        \limsup_{i\to\infty}\VolB_{g_{i,0}}(x_i,1)\le\omega_n.
    \end{equation}
    Throughout this proof, we denote by $o(1)$ quantities tending to zero
            as $i\to\infty$.
    If the rate of convergence as $i\to\infty$ depends only
            on $n$ and $S$, we write $\hat o(1)$.

    \bigskip
    \noindent\emph{Volume of interior balls.}
    Fix $h\in(0,1)$ and take $\ell:=10^{-4}h$.
    For any $y\in B_{g_{i,0}}(x_i,1-h/8)$, by applying
            Lemma~\ref{lem:small-radius-volume} to $B_{g_{i,0}}(y,h/10)$
            for sufficiently large $i$, we have
    \[
        \VolB_{g_{i,0}}(y,r)\le2\omega_n r^n
                \quad\text{for all}\quad r\in(0,\ell].
    \]
    Let $\delta_1,\Lambda_1,L,\hat T>0$ be the constants in
            \cite[Theorem~1.1]{LL26ComposMath} with $v_0=2\omega_n$ and
            $C_s=S$.
    For sufficiently large $i$ we have $\varepsilon_i\le\delta_1$.
    Then we can apply \cite[Theorem~1.1]{LL26ComposMath} to $\ell^{-2}g_{i,0}$
            with $x_0=x_i$ and $\bar r=(1-h/4)/\ell-1$ to obtain a Ricci flow
            $\tilde g_i(t)$ on $B_{g_{i,0}}(x_i,1-h/4)\times[0,\hat T]$
            with $\tilde g_i(0)=\ell^{-2}g_{i,0}$.
    For all $y\in B_{g_{i,0}}(x_i,1-h/4)$ and $0<t\le\hat T$,
            it satisfies estimates as in
            \eqref{eq:ll-curv}--\eqref{eq:ll-entropy}
            with $\tilde g_i(t)$ in place of $g_i(t)$.

    Let $\tilde t_i:=\sqrt{\varepsilon_i}\to0^+$ and denote by $C$
            various positive constants depending only on $n$ and $S$.
    Fix $z\in B_{g_{i,0}}(x_i,1-h/2)$.
    By the curvature estimates and the shrinking balls lemma
            \cite[Corollary~3.3]{ST22JDG}, for all sufficiently large $i$,
            we have
    \[
        B_{\tilde g_i(t)}(z,48)\subset\subset B_{\tilde g_i(0)}(z,49)
                \subset\subset B_{g_{i,0}}\Bigl(x_i,1-\frac{h}{4}\Bigr)
                \quad\text{for all}\quad t\in[0,\tilde t_i].
    \]
    As in the proof of Lemma~\ref{lem:small-radius-volume}, we apply
            Lemmas~\ref{lem:distance-interior}
            and~\ref{lem:higher-order-local-energy}
            as in \eqref{eq:upper-distance-core}
            and \eqref{eq:curvature-estimate-core}, respectively, to obtain
    \begin{equation}
        \label{eq:buffered-dist-0}
        d_{\tilde g_i(t)}(y,z)\le d_{\tilde g_i(0)}(y,z)+Ct^\frac{1}{2n-1},
    \end{equation}
    for all $y\in B_{\tilde g_i(0)}(z,1)$ and $t\in[0,\tilde t_i]$, and
    \[
        |\Rm|_{\tilde g_i(\tilde t_i)}(z)
                \le C\tilde t_i^{-1}\left(\varepsilon_i+\tilde t_i^2\right)
                =2C\sqrt{\varepsilon_i}.
    \]

    Let $E\subset B_{g_{i,0}}(x_i,1-h/2)$ be a measurable set and define
    \[
        E^+:=\bigcup_{y\in E}B_{g_{i,0}}\Bigl(y,\frac{\ell}{8}\Bigr)
                =\bigcup_{y\in E}B_{\tilde g_i(0)}\Bigl(y,\frac{1}{8}\Bigr).
    \]
    Choose a maximal $1/4$-separated set in $E$ with respect to $\tilde g_i(0)$
            and denote its cardinality by $N$.
    Since the $\tilde g_i(0)$-balls of radius $1/8$ about these points
            are disjoint in $E^+$, by the volume lower bound
            \eqref{eq:noncollapse}, we have
    \[
        N\le C\Vol_{\tilde g_i(0)}(E^+).
    \]
    By the maximality of the separated set and the distance estimate
            \eqref{eq:buffered-dist-0}, for sufficiently large $i$,
            the $\tilde g_i(t)$-balls of radius $1/2$ about the same centers
            cover $E$ for all $t\in[0,\tilde t_i]$.
    As in the proof of \eqref{eq:volume-error}, we sum the curvature
            integrals over these $N$ balls using \eqref{eq:ll-energy} for
            $\tilde g_i$ and apply \eqref{eq:volume-variation} to $E$ to obtain
    \begin{align*}
        \left|\Vol_{\tilde g_i(\tilde t_i)}(E)^\frac2n
                -\Vol_{\tilde g_i(0)}(E)^\frac2n\right|
                &\le C N^\frac2n\int_0^{\tilde t_i}
                \bigl(\varepsilon_i+t^\frac2n\bigr)\,dt\\
        &\le C\sqrt{\varepsilon_i}\bigl(\varepsilon_i
                +\varepsilon_i^\frac1n\bigr)\Vol_{\tilde g_i(0)}(E^+)^\frac2n.
    \end{align*}
    By the mean value theorem, we have
    \[
        \left|\Vol_{\tilde g_i(\tilde t_i)}(E)-\Vol_{\tilde g_i(0)}(E)\right|
                \le\hat o(1)\Vol_{\tilde g_i(0)}(E^+).
    \]

    Let $g_i(t):=\ell^2\tilde g_i(\ell^{-2}t)$ for $t\in[0,\ell^2\hat T]$
            and let $t_i:=\ell^2\tilde t_i=\ell^2\sqrt{\varepsilon_i}$.
    Then $g_i(0)=g_{i,0}$.
    For the fixed $z\in B_{g_{i,0}}(x_i,1-h/2)$, by scaling the distance
            and curvature estimates back, we obtain
    \[
        d_{g_i(t)}(y,z)\le d_{g_{i,0}}(y,z)+C\ell(\ell^{-2}t)^\frac{1}{2n-1},
    \]
    for all $y\in B_{g_{i,0}}(z,\ell)$ and $t\in[0,t_i]$, and
    \begin{equation}
        \label{eq:buffered-curvature}
        h^2|\Rm|_{g_i(t_i)}(z)\le C\sqrt{\varepsilon_i}.
    \end{equation}
    By scaling the volume estimate back, we have
    \begin{equation}
        \label{eq:buffered-volume-transfer}
        \left|\Vol_{g_i(t_i)}(E)-\Vol_{g_{i,0}}(E)\right|
        \le\hat o(1)\Vol_{g_{i,0}}(E^+).
    \end{equation}
    Moreover, if $y$ and $z$ are joined by a minimizing geodesic
            with respect to $g_{i,0}$ in $B_{g_{i,0}}(x_i,1-h/2)$, we can
            divide it into arcs of length less than $\ell$ and then
            sum the errors to obtain
    \begin{equation}
        \label{eq:buffered-distance}
        d_{g_i(t)}(y,z)\le d_{g_{i,0}}(y,z)
                +C\bigl(d_{g_{i,0}}(y,z)+\ell\bigr)\varepsilon_i^\frac{1}{4n-2}
                \quad\text{for all}\quad t\in[0,t_i].
    \end{equation}

    Now fix $r\in(0,1)$ and take $h=1-r$.
    By \eqref{eq:buffered-distance}, curvature estimate \eqref{eq:ll-curv}
            and the shrinking balls lemma \cite[Corollary~3.3]{ST22JDG},
            we have
    \[
        B_{g_{i,0}}(x_i,r)\subset\subset B_{g_i(t_i)}(x_i,r+o(1))
                \subset\subset B_{g_{i,0}}(x_i,1-h/2).
    \]
    By \eqref{eq:buffered-curvature} and volume comparison, we have
    \[
        \limsup_{i\to\infty}\Vol_{g_i(t_i)}(B_{g_{i,0}}(x_i,r))
                \le\limsup_{i\to\infty}\VolB_{g_i(t_i)}(x_i,r+o(1))
                \le\omega_n r^n.
    \]
    Take $E=B_{g_{i,0}}(x_i,r)$.
    Then $E^+\subset B_{g_{i,0}}(x_i,1)$.
    By \eqref{eq:buffered-volume-transfer}, we obtain
    \begin{equation}
        \label{eq:single-ball-interior-limsup}
        \VolB_{g_{i,0}}(x_i,r)\le\omega_n r^n+o(1)(1+\VolB_{g_{i,0}}(x_i,1)).
    \end{equation}

    \bigskip
    \noindent\emph{Volume near the boundary.}
    Let $K:=100n$ and $h_j:=2^{-j}/K$ for $j\ge0$.
    Then $Kh_j=2^{-j}$.
    Consider
    \[
        A_j:=\{1-2h_j<d_{g_{i,0}}(\cdot,x_i)<1-h_j\}.
    \]
    Fix $j\ge2$.
    We need to compare the volumes of $A_j$ and $A_{j-1}$.
    Construct flows as above with $h=h_j$.
    Let $\bar B_j:=\overline{B_{g_{i,0}}(x_i,1-Kh_j)}$ and choose a finite
            $\varepsilon_i h_j$-net $N_j\subset\bar B_j$
            with respect to $g_i(t_i)$.
    For any $y\in B_{g_{i,0}}(x_i,1-h_j/2)$, we have
            $d_{g_{i,0}}(y,\bar B_j)<Kh_j$.
    By \eqref{eq:buffered-distance}, we have
    \begin{align*}
        d_{g_i(t_i)}(y,N_j)&\le\varepsilon_ih_j+d_{g_{i,0}}(y,\bar B_j)
                +C\varepsilon_i^\frac{1}{4n-2}h_j\\
        &\le d_{g_{i,0}}(y,\bar B_j)+\delta_i h_j,
    \end{align*}
    where $\delta_i:=(C+1)\varepsilon_i^{1/(4n-2)}\to0^+$.
    Conversely, since $\sqrt{t_i}=10^{-4}\varepsilon_i^{1/4}h_j$,
            by the shrinking balls lemma \cite[Corollary~3.3]{ST22JDG},
            for all $p\in N_j$ and $0<s\le(K-1+\delta_i)h_j$, we have
    \[
        B_{g_i(t_i)}(p,s)\subset B_{g_{i,0}}(p,s+\delta_i h_j)
                \subset\subset B_{g_{i,0}}(x_i,1-h_j/2),
    \]
    for sufficiently large $i$, independently of $j$.
    Thus,
    \[
        d_{g_{i,0}}(y,\bar B_j)\le d_{g_{i,0}}(y,N_j)
                \le d_{g_i(t_i)}(y,N_j)+\delta_i h_j,
    \]
    whenever $d_{g_i(t_i)}(y,N_j)<(K-1+\delta_i)h_j$.
    Define
    \begin{align*}
        A_j^+&:=\{(K-2-\delta_i)h_j<d_{g_i(t_i)}(\cdot,N_j)
                <(K-1+\delta_i)h_j\},\\
        A_{j-1}^-&:=\{(K-4+\delta_i)h_j<d_{g_i(t_i)}(\cdot,N_j)
                <(K-2-\delta_i)h_j\}.
    \end{align*}
    Therefore,
    \[
        A_{j-1}^-\subset A_{j-1},\qquad A_j\subset A_j^+.
    \]

    Let $\hat g:=h_j^{-2}g_i(t_i)$.
    By \eqref{eq:buffered-curvature}, we have $|\Rm|_{\hat g}\le
            C\sqrt{\varepsilon_i}$ on $B_{g_{i,0}}(x_i,1-h_j/2)$.
    For all $p\in N_j$, define the Voronoi region
    \[
        \mathrm{Vor}(p):=\{y\in B_{g_{i,0}}(x_i,1-h_j/2)\mid
                d_{\hat g}(y,p)\le d_{\hat g}(y,q)\text{ for all }q\in N_j\}.
    \]

    \begin{figure}[htbp]
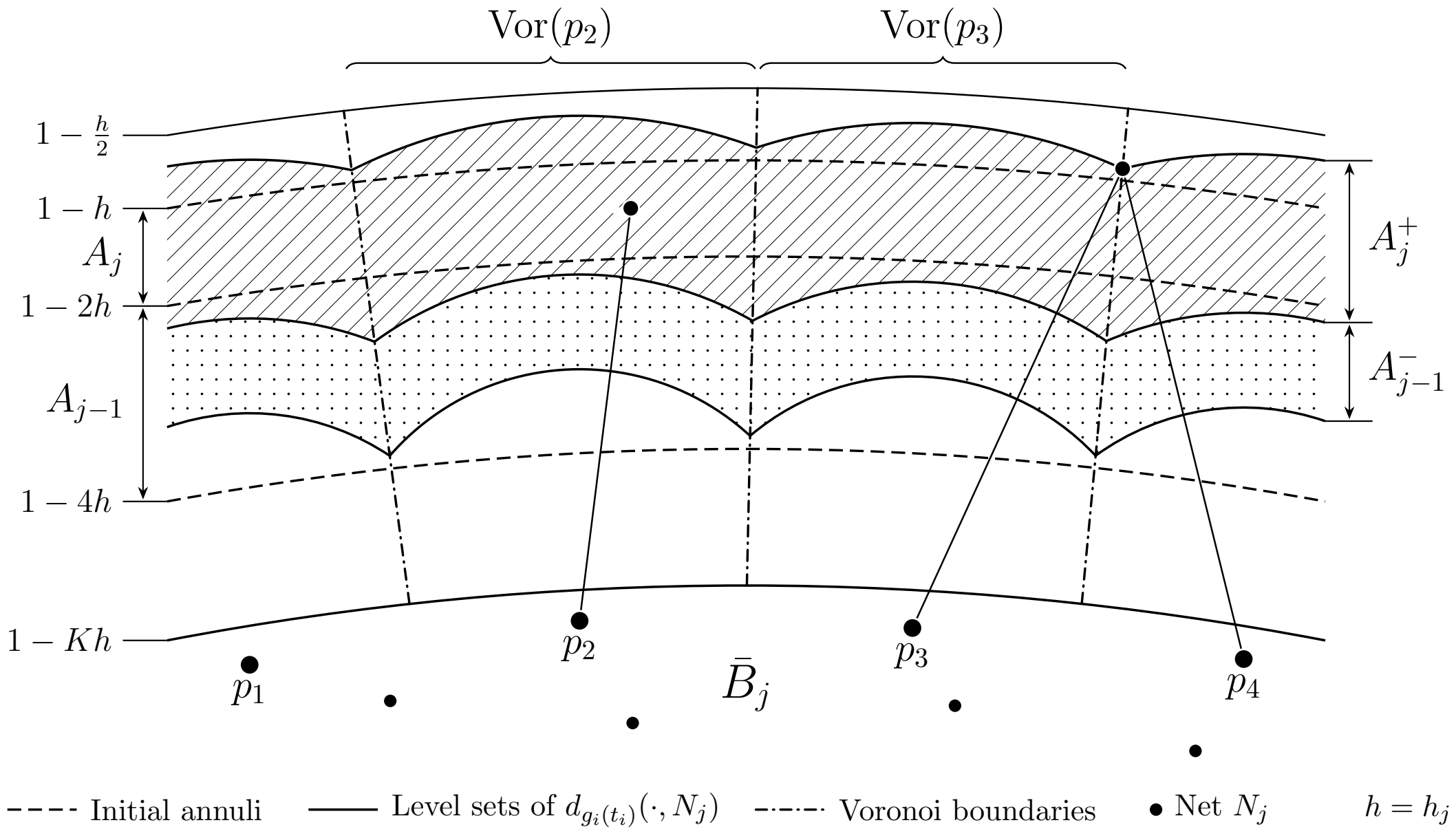

        \centering
        \BoundaryAnnuliDiagram
        \caption{Boundary annuli and Voronoi regions.}
    \end{figure}

    Note that $\mathrm{Vor}(p)\cap B_{\hat g}(p,K-1+\delta_i)$ is star-shaped
            with respect to $p$.
    If $A_{j-1}^-\cap\mathrm{Vor}(p)$ has zero volume,
            so does $A_j^+\cap\mathrm{Vor}(p)$.
    We may assume that $A_{j-1}^-\cap\mathrm{Vor}(p)$ has positive volume.
    Since both $A_j^+\cap\mathrm{Vor}(p)$ and $A_{j-1}^-\cap\mathrm{Vor}(p)$
            are part of an annulus about $p$ with respect to $\hat g$,
            by volume comparison \cite[Theorem~2.1]{Li12Book}, we have
    \[
        \limsup_{i\to\infty}\frac{\Vol_{\hat g}(A_j^+\cap\mathrm{Vor}(p))}
             {\Vol_{\hat g}(A_{j-1}^-\cap\mathrm{Vor}(p))}
        \le\frac{\int_{K-2}^{K-1}s^{n-1}\,ds}{\int_{K-4}^{K-2}s^{n-1}\,ds}
        \le\frac12\left(\frac{K-1}{K-4}\right)^{n-1}<\frac23.
    \]
    Since the Voronoi regions $\mathrm{Vor}(p)$ cover
            $B_{g_{i,0}}(x_i,1-h_j/2)$ and are disjoint up to a set of zero
            volume, by summing over $p\in N_j$ and scaling back, we obtain
    \[
        \Vol_{g_i(t_i)}(A_j)\le\frac23\Vol_{g_i(t_i)}(A_{j-1}),
    \]
    for all sufficiently large $i$, independently of $j$.
    By \eqref{eq:buffered-volume-transfer}, we have
    \begin{equation}
        \label{eq:volume-transfer}
        \Vol_{g_{i,0}}(A_j)\le\frac23\Vol_{g_{i,0}}(A_{j-1})
                +\hat o(1)\sum_{k=j-2}^{j+1}\Vol_{g_{i,0}}(A_k).
    \end{equation}

    Let $W_j:=\sum\limits_{k\ge j}\Vol_{g_{i,0}}(A_k)$.
    By summing \eqref{eq:volume-transfer} for all $k\ge j$, we obtain
    \[
        W_j\le\frac23 W_{j-1}+\hat o(1)W_{j-2}\le\frac34 W_{j-2},
    \]
    for all sufficiently large $i$, independently of $j$.
    Thus,
    \begin{align*}
        \VolB_{g_{i,0}}(x_i,1)&=\VolB_{g_{i,0}}(x_i,1-2h_{2j})+W_{2j}\\
        &\le\VolB_{g_{i,0}}(x_i,1-2h_{2j})+(3/4)^j\VolB_{g_{i,0}}(x_i,1).
    \end{align*}
    By applying \eqref{eq:single-ball-interior-limsup} with $r=1-2h_{2j}$,
            we have
    \[
        \bigl(1-(3/4)^j-o(1)\bigr)\VolB_{g_{i,0}}(x_i,1)
                \le\omega_n(1-2h_{2j})^n+o(1).
    \]
    By letting $i\to\infty$, followed by $j\to\infty$, we obtain
            \eqref{eq:volume-limsup}.
\end{proof}

\subsection{Proofs of Corollaries~\ref{thm:local-existence}--\ref{cor:global}}
\label{subsec:corollary-proofs}

\begin{proof}[Proof of Corollaries~\ref{thm:local-existence}
        and~\ref{cor:smoothing}]
    In both cases, by applying Theorem~\ref{thm:volume} with
            $R=1$ and $v=2\omega_n$, we have
    \[
        \VolB_{g_0}(x,r)\le2\omega_n r^n
        \quad\text{for all}\quad r\in(0,1],
    \]
    provided $\varepsilon_*>0$ is sufficiently small.
    Then, after decreasing $\varepsilon_*$ if necessary, we can apply
            \cite[Theorems~1.1 and~3.5]{LL26ComposMath}, respectively,
            with $v_0=2\omega_n$ and $C_s=S$ to obtain the desired Ricci flows.
\end{proof}

\begin{proof}[Proof of Corollary~\ref{cor:compactness}]
    By applying Theorem~\ref{thm:volume} as above, we have
    \[
        \VolB_{g_i}(x,r)\le2\omega_n r^n
        \quad\text{for all}\quad x\in M_i\quad\text{and}\quad r\in(0,1],
    \]
    provided $\varepsilon_*>0$ is sufficiently small.
    Then we can apply \cite[Theorem~1.3]{LL26ComposMath} with $C_s=S$,
            $v_0=2\omega_n$, $\Lambda_0=\varepsilon_*$ and $D_0=D$ to obtain
            a subsequence converging in the Gromov--Hausdorff sense to a
            compact metric space $(X,d_\infty)$.
    Let $\delta_1(n,S)>0$ be the constant in \cite[Theorem~1.1]{LL26ComposMath}
            with $v_0=2\omega_n$ and $C_s=S$.
    By decreasing $\varepsilon_*$ if necessary, we may assume that
            $\varepsilon_*<\delta_1/2$.
    By \cite[Claim~4.3]{LL26ComposMath}, the singular set is empty.
    As explained in \cite[Remark~4.4]{LL26ComposMath}, there exist Ricci flows
            $g_i(t)$ with $g_i(0)=g_i$ on $M_i\times[0,\hat T]$
            for some $\hat T>0$ and $X$ admits a smooth structure.
    Moreover, $(M_i,g_i(\hat T))$ converges, after passing to a further
            subsequence, smoothly to a closed Riemannian manifold $(X,h)$.
    As in the proof of \cite[Theorem~1.3]{LL26ComposMath}, the distance
            estimates in \cite[(4.1)]{LL26ComposMath} pass to the limit
            at $t=\hat T$.
    Then there exists $\alpha=\alpha(n,S)\in(0,1)$ such that the identity map
            $\operatorname{id}:(X,d_\infty)\to(X,d_h)$ is locally bi-H\"older
            with exponent $\alpha$.
    By compactness, the same holds globally.
    Since any smooth Riemannian metric on $X$ is uniformly equivalent to
            $h$, the conclusion follows.
\end{proof}

\begin{proof}[Proof of Corollary~\ref{cor:global}]
    For all $x\in M$ and $R>0$, by applying Theorem~\ref{thm:volume} with
            $v=2\omega_n$, we obtain the volume upper bound
    \[
        \VolB_{g_0}(x,R)\le2\omega_n R^n,
    \]
    provided $\varepsilon_*>0$ is sufficiently small in terms of $n$ and $S$.
    By decreasing $\varepsilon_*$ if necessary, we can apply
            \cite[Theorem~1.4]{LL26ComposMath} with $v_0=2\omega_n$ and $C_s=S$
            to obtain that $M$ is diffeomorphic to $\mathbb R^n$.

    To prove the bi-H\"older estimates, we first apply
            \cite[Theorem~5.1]{LL26ComposMath}, decreasing $\varepsilon_*$ if
            necessary, to obtain a smooth complete Ricci flow $g(t)$ on
            $M\times[0,\infty)$ with $g(0)=g_0$ satisfying
    \[
        |\Rm|_{g(t)}\le\frac{\Lambda\varepsilon}{t},\qquad
        \inj_{g(t)}\ge\sqrt t,\qquad
        \|\Rm\|_{L^{n/2}(M,g(t))}\le\varepsilon,
    \]
    for all $t>0$, where $\Lambda(n,S)>0$ is the constant asserted
            in \cite[Theorem~5.1]{LL26ComposMath}.
    By decreasing $\varepsilon_*$ if necessary, we may assume
            $(n-1)\Lambda\varepsilon\le1/4$, $\varepsilon\le1$ and
            $\beta_n\sqrt{\Lambda\varepsilon}\le1/2$, where $\beta_n$ is
            the constant in the shrinking balls lemma
            \cite[Corollary~3.3]{ST22JDG}.

    For any $x,y\in M$ with $x\ne y$ and $0<s\le t$, by the distance distortion
            estimate along the Ricci flow, we have
    \begin{equation}
        \label{eq:global-distance-distortion}
        \left(\frac{t}{s}\right)^{-(n-1)\Lambda\varepsilon}
                \le\frac{d_{g(t)}(x,y)}{d_{g(s)}(x,y)}
                \le\left(\frac{t}{s}\right)^{(n-1)\Lambda\varepsilon}.
    \end{equation}
    By applying Lemma~\ref{lem:distance-interior} to
            $\tilde g(\tau):=d_{g_0}(x,y)^{-2}g(d_{g_0}(x,y)^2\tau)$
            with $q=x$, $L=2$, $p=n/2$ and $\alpha=i_0=\sigma=1$, together with
            the shrinking balls lemma \cite[Corollary~3.3]{ST22JDG}, we have
    \[
        1-\tfrac12\sqrt\tau\le d_{\tilde g(\tau)}(x,y)\le1+2C_1\tau^{1/(2n-1)}
        \quad\text{for all}\quad\tau\in(0,\hat T_1],
    \]
    where $C_1(n)>0$ and $\hat T_1(n)>0$ are the constants asserted
            in Lemma~\ref{lem:distance-interior}.
    Thus, there exists $c_n\in(0,1)$ depending only on $n$ such that
            $d_{\tilde g(c_n)}(x,y)\in(1/2,2)$.
    Therefore, whenever $d_{g_0}(x,y)\le\sqrt t$, by taking
            $s=c_n d_{g_0}(x,y)^2\le t$ in
            \eqref{eq:global-distance-distortion}, we have
    \begin{equation}
        \label{eq:global-distortion}
        C_n^{-1}\left(\frac{d_{g_0}(x,y)}{\sqrt t}\right)
                ^{1+2(n-1)\Lambda\varepsilon}\le\frac{d_{g(t)}(x,y)}{\sqrt t}
                \le C_n\left(\frac{d_{g_0}(x,y)}{\sqrt t}\right)
                ^{1-2(n-1)\Lambda\varepsilon},
    \end{equation}
    where $C_n:=2c_n^{-1/4}>2$.

    Fix $p\in M$.
    Let $\{e_j\}_{j=1}^n$ be a $g_0$-orthonormal basis of $T_pM$ and evolve
            it using Uhlenbeck's trick to obtain a $g(t)$-orthonormal basis
            $\{e_j(t)\}_{j=1}^n$ of $T_pM$ for each $t\ge0$.
    Now identify $(T_pM,g(t))$ with $\mathbb R^n$ for each $t\ge0$ by mapping
            $\{e_j(t)\}_{j=1}^n$ to the standard basis of $\mathbb R^n$.
    Consider
    \[
        \Phi:\mathbb R^n\to M,\qquad v\mapsto\exp_p^{g(16|v|^2)}v.
    \]
    By the second proof of \cite[Theorem~1.1]{HP26BLMS}, see also
            \cite[proof of Theorem~5.7]{Wang2010}, $\Phi$ is a diffeomorphism.
    For any $v,w\in\mathbb R^n$ with $|v|\ge|w|$ and $v\ne0$, we claim that
    \begin{equation}
        \label{eq:global-chart}
        \frac{1}{2}|v-w|\le d_{g(16|v|^2)}(\Phi(v),\Phi(w))\le2|v-w|,
    \end{equation}
    provided $\varepsilon_*$ is sufficiently small.
    By scaling, it suffices to prove the claim for $|v|=1$.

    Suppose the claim fails.
    Then there exist flows $(M_i,g_i(t),p_i)$ as above with
            $\varepsilon_i\to0^+$ and $v_i,w_i\in\mathbb R^n$ with
            $v_i\ne w_i$ and $|w_i|\le|v_i|=1$ such that
            \eqref{eq:global-chart} fails.
    Denote the corresponding orthonormal bases and diffeomorphisms by
            $\{e_{i,j}(t)\}_{j=1}^n$ and $\Phi_i$, respectively.
    By passing to a subsequence, we may assume that $v_i\to v$ and $w_i\to w$.
    Whenever $w_i\ne0$, by \eqref{eq:global-distance-distortion} with
            $s=16|w_i|^2$, we have
    \[
        d_{g_i(16)}(\Phi_i(w_i),p_i)
                \le|w_i|^{-1/2}d_{g_i(16|w_i|^2)}(\Phi_i(w_i),p_i)
                =\sqrt{|w_i|}.
    \]
    If $w=0$, then both $d_{g_i(16)}(\Phi_i(v_i),\Phi_i(w_i))$ and
            $|v_i-w_i|$ tend to $1$, a contradiction.
    Suppose $w\ne0$.
    By Hamilton's compactness \cite{Hamilton95AJM} and a diagonal argument,
            after passing to a subsequence, we may assume that
            $(M_i,g_i(t),p_i)$ converges in the smooth pointed Cheeger--Gromov
            sense on $(0,+\infty)$ to a complete static flat Ricci flow.
    Since $\inj_{g_i(16)}\ge4$, the exponential map $\exp_{p_i}^{g_i(16)}$
            and the orthonormal basis $\{e_{i,j}(16)\}_{j=1}^n$ determine
            $g_i(16)$-normal coordinates on $B_{g_i(16)}(p_i,4)$.
    In these coordinates, $(\exp_{p_i}^{g_i(16)})^*g_i(t)$ converge smoothly
            to the Euclidean metric on any compact subset
            of $B(0,4)\times(0,\infty)$ and $\{e_{i,j}(t)\}_{j=1}^n$ converges
            smoothly to the standard basis on any compact subinterval
            of $(0,\infty)$.
    For all $u\in B(0,2)\setminus\{0\}$, by
            \eqref{eq:global-distance-distortion}, we have
            $d_{g_i(16)}(p_i,\Phi_i(u))\le\max\{|u|^{1/2},|u|^{3/2}\}<4$.
    By the smooth convergence of bases and pullback metrics, we obtain
    \[
        \tilde\Phi_i:=(\exp_{p_i}^{g_i(16)})^{-1}\circ\Phi_i
                \to\operatorname{id}
        \quad\text{in}\quad C^\infty_{\mathrm{loc}}(B(0,2)\setminus\{0\}).
    \]
    For $v=w\ne0$, we have $\sup\limits_{[v_i,w_i]}|D\tilde\Phi_i-I|\to0$ and
            hence $\big|\tilde\Phi_i(v_i)-\tilde\Phi_i(w_i)\big|
            =(1+o(1))|v_i-w_i|$ by the fundamental theorem of calculus.
    For the case $v\ne w$, this follows directly from the smooth convergence
            of $\tilde\Phi_i$.
    Since $\Phi_i(v_i),\Phi_i(w_i)\in\overline{B_{g_i(16)}(p_i,1)}$,
            any minimizing $g_i(16)$-geodesic joining them lies in
            $\overline{B_{g_i(16)}(p_i,2)}$.
    Therefore,
    \begin{align*}
        d_{g_i(16)}(\Phi_i(v_i),\Phi_i(w_i))
                &=(1+o(1))\big|\tilde\Phi_i(v_i)-\tilde\Phi_i(w_i)\big|\\
        &=(1+o(1))|v_i-w_i|,
    \end{align*}
    a contradiction.
    This proves the claim \eqref{eq:global-chart}.

    Let $\Psi:=\Phi^{-1}$.
    Then $\Psi(p)=0$.
    For any $R>0$, fix $x,y\in B_{g_0}(p,R)$ with $x\ne y$.
    Denote $v:=\Psi(x)$ and $w:=\Psi(y)$.
    We may assume that $|v|\ge|w|$.
    Clearly, $d_{g(16|v|^2)}(x,p)=|v|$ and $d_{g(16|w|^2)}(y,p)=|w|$.
    If $w\ne0$, by \eqref{eq:global-distance-distortion} with $s=16|w|^2$,
            we have $d_{g(16|v|^2)}(y,p)\le(|v|/|w|)^{1/2}|w|\le|v|$.
    By the shrinking balls lemma \cite[Corollary~3.3]{ST22JDG}, we have
    \[
        d_{g_0}(x,y)\le d_{g(16|v|^2)}(x,y)+2|v|\le4|v|.
    \]
    Then we can apply \eqref{eq:global-distortion} to $x,y$ with $t=16|v|^2$
            and use \eqref{eq:global-chart} to obtain
    \[
        \frac{1}{2C_n}\left(\frac{d_{g_0}(x,y)}{4|v|}\right)
                ^{1+2(n-1)\Lambda\varepsilon}
        \le\frac{|\Psi(x)-\Psi(y)|}{4|v|}
        \le 2C_n\left(\frac{d_{g_0}(x,y)}{4|v|}\right)
                ^{1-2(n-1)\Lambda\varepsilon}.
    \]
    Since $d_{g_0}(x,y)/(2R)\in(0,1)$, to show \eqref{eq:bi-holder}, it
            suffices to bound $2|v|/R$ from above.
    Indeed, by the shrinking balls lemma \cite[Corollary~3.3]{ST22JDG}, we have
    \[
        d_{g_0}(x,p)\le d_{g(16|v|^2)}(x,p)+2|v|=3|v|<4|v|.
    \]
    Then we can apply \eqref{eq:global-distortion} to $x,p$ with $t=16|v|^2$
            to obtain
    \begin{align*}
        \frac14=\frac{d_{g(16|v|^2)}(x,p)}{4|v|}
                \le C_n\left(\frac{d_{g_0}(x,p)}{4|v|}\right)
                ^{1-2(n-1)\Lambda\varepsilon}
                \le C_n\left(\frac{R}{4|v|}\right)^{1/2}.
    \end{align*}
    This completes the proof.
\end{proof}

\bibliographystyle{amsplain}
\bibliography{refs}
\end{document}